\documentclass[a4paper,reqno,11pt]{amsart}
\usepackage{mathrsfs}
\usepackage{txfonts}
\usepackage{amssymb}
\usepackage{amsfonts,color,amsmath,amsthm,amssymb,stmaryrd,esint,extarrows,chemarrow}
\usepackage[numbers,sort&compress]{natbib}
\usepackage{hyperref}
\hypersetup{
    bookmarksnumbered=true,
    colorlinks=false,
    pdfborder={0 0 1},
    linkcolor=blue,
    citecolor=green,
    urlcolor=magenta,
}

\usepackage{bookmark}

\newtheorem{Theorem}{Theorem}[section]
\newtheorem{Lemma}{Lemma}[section]
\newtheorem{Proposition}{Proposition}[section]
\newtheorem{Remark}{Remark}[section]
\newtheorem{Corollary}{Corollary}[section]

\numberwithin{equation}{section}
\usepackage[left=1 in, right=1 in,top=1 in, bottom=1 in]{geometry}

\def\XXint#1#2#3{{\setbox0=\hbox{$#1{#2#3}{\int}$ }
\vcenter{\hbox{$#2#3$ }}\kern-.6\wd0}}

\DeclareMathOperator{\diver}{div}
\DeclareMathOperator{\cur}{curl}
\def\r3{\mathbb{R}^3}
\newcommand{\na}{\nabla}

\newcommand{\de}{\delta}

\newcommand{\pa}{\partial}

\makeatletter
\@namedef{subjclassname@2020}{\textup{2020} Mathematics Subject Classification}
\makeatother
\allowdisplaybreaks
\begin{document}
\bibliographystyle{plain}

\title[O\MakeLowercase{ptimal Decay for Viscoelastic Two-Fluid Systems}]{G\MakeLowercase{lobal Well-Posedness and Optimal Decay Rates for the Three-Dimensional Compressible Viscoelastic Two-Fluid System}}


\author{Yong Wang}
\address{Yong Wang \newline School of Mathematical Sciences, Key Laboratory of Mathematical Foundation and Computation in Nonlinear Sciences of Guangdong Higher Education Institutes, South China Normal University, Guangzhou, Guangdong 510631, China}
\email{wangyongxmu@163.com}

\author{Wenpei Wu$^\ast$}
\address{Wenpei Wu \newline School of Mathematics and Computational Science, Xiangtan University, Xiangtan, 411105, China
}
\email{wenpeiwu16@163.com}

\thanks{$^\ast$ Corresponding author: Wenpei Wu (wenpeiwu16@163.com)}

\begin{abstract}
We establish global existence, uniqueness, and optimal decay rates for solutions to the three-dimensional compressible viscoelastic two-fluid system with small initial data. The viscosity coefficients of the two fluids need not be equal. Our proof combines time-weighted energy estimates with estimates in negative-order Sobolev and Besov spaces.
If the initial perturbation, including the initial electric field, belongs to $\dot{H}^{-s}$ for $0\leq s<3/2$ or to $\dot{B}^{-s}_{2,\infty}$ for $0<s\leq 3/2$, we obtain the optimal $L^2$ decay rate $(1+t)^{-\frac{\ell+s}{2}}$ for spatial derivatives of order $0\leq \ell\leq N-1$ of the solution perturbation, where $N$ is the order of Sobolev regularity of the initial data. The corresponding derivatives of the density difference decay at the faster rate $(1+t)^{-\frac{\ell+s+1}{2}}$ for $0\leq \ell\leq N-2$. If $s\geq1$, these estimates extend to $\ell=N$ and $\ell=N-1$, respectively.
\end{abstract}

\keywords{Viscoelastic two-fluid systems; Global solutions; Optimal time-decay rates; Energy methods.}
\subjclass[2020]{76A10; 35B40; 35Q35.}

\maketitle
\section{Introduction}

In this paper, we consider the initial value problem for the compressible viscoelastic two-fluid equations \cite{WW2023}: for $x\in \mathbb{R}^{3}, t\geq0$,
\begin{align}\label{1.1}
\begin{cases}
\rho_{-t} +\diver (\rho_{-} u_{-})=0,\\
(\rho_{-} u_{-})_t+\diver (\rho_{-} u_{-}\otimes u_{-})+\nabla p_{-}=\mu_{-} \Delta u_{-}+(\mu_{-}+\lambda_{-})\nabla \diver  u_{-}+c_{-}^2\diver (\rho_{-} \mathbb{F}_{-}\mathbb{F}_{-}^{\top})+\rho_{-}\nabla\phi,\\
\mathbb{F}_{-t}+u_{-}\cdot\nabla \mathbb{F}_{-}=\nabla u_{-}\mathbb{F}_{-},\\
\rho_{+t} +\diver (\rho_{+} u_{+})=0,\\
(\rho_{+} u_{+})_t+\diver (\rho_{+} u_{+}\otimes u_{+})+\nabla p_{+}=\mu_{+} \Delta u_{+}+(\mu_{+}+\lambda_{+})\nabla \diver  u_{+}+c_{+}^2\diver (\rho_{+} \mathbb{F}_{+}\mathbb{F}_{+}^{\top})-\rho_{+}\nabla\phi,\\
\mathbb{F}_{+t}+u_{+}\cdot\nabla \mathbb{F}_{+}=\nabla u_{+}\mathbb{F}_{+},\\
\Delta \phi=\rho_{-}-\rho_{+}.
\end{cases}
\end{align}
We impose the following initial and far-field conditions
\begin{align}\label{1.1'}
\begin{cases}
(\rho_{-}, u_{-}, \mathbb{F}_{-},\rho_{+}, u_{+}, \mathbb{F}_{+})(x,t)|_{t=0}=(\rho_{-0}, u_{-0}, \mathbb{F}_{-0}, \rho_{+0}, u_{+0},\mathbb{F}_{+0})(x), \\
(\rho_{-}, u_{-}, \mathbb{F}_{-},\rho_{+}, u_{+}, \mathbb{F}_{+},\phi)(x,t)\to(1, 0, \mathbb{I}, 1, 0, \mathbb{I},0),\ |x|\to\infty.
\end{cases}
\end{align}
The system \eqref{1.1} consists of equations for the positively and negatively charged fluids (e.g., ions and electrons). For each fluid, \eqref{1.1} comprises a continuity equation, a momentum equation, and an evolution equation for the deformation gradient. The two fluids are coupled through the electrostatic potential. Here, $\rho_{\pm}$, $u_{\pm}$, and $\mathbb{F}_{\pm}$ denote the number density, velocity, and deformation gradient of the positively and negatively charged fluids, with the sign indicating the charge. The constants $c_{\pm}$ are the corresponding elastic wave speeds. The electrostatic potential $\phi=\phi(x,t)$ is coupled with the density $\rho_{\pm}$ through the Poisson equation. The symbol $\mathbb{F}_{\pm}^{\top}$ denotes the transpose matrix of $\mathbb{F}_{\pm}$. The pressures $p_{\pm}=p_{\pm}(\rho_{\pm})$ are smooth functions of the respective densities and satisfy $p_{\pm}'(\rho_{\pm})>0$ for $\rho_{\pm}>0$. Without loss of generality, we assume $p_{\pm}^{\prime}(1)=1$. We also assume that the constant viscosity coefficients $\mu$ and $\lambda$ satisfy
\[\mu_{\pm}>0,\ \lambda_{\pm}+\frac{2}{3}\mu_{\pm}\ge0.\]

At high temperatures and velocities, ions and electrons in a plasma tend to behave as two distinct fluids owing to their differing physical properties, notably inertia and charge. One of the fundamental fluid models for describing plasma dynamics is the two-fluid model, in which two compressible fluids -- consisting of ions and electrons -- interact through their self-consistent electromagnetic field. In the present work, we formally neglect the magnetic field and study the compressible viscoelastic two-fluid system \eqref{1.1} in three dimensions. This model describes the dynamics of two charged fluids interacting through a self-consistent electrostatic field.

In the absence of the bipolar structure and the electric field, the system \eqref{1.1} reduces formally to the classical compressible viscoelastic fluid of Oldroyd-B type:
 \begin{align*}
\begin{cases}
\rho_t +\diver (\rho u)=0,\\
(\rho u)_t+\diver (\rho u\otimes u)+\nabla p=\mu \Delta u+(\mu+\lambda)\nabla \diver  u+c^2\diver (\rho \mathbb{F}\mathbb{F}^{\top}),\\
\mathbb{F}_t+u\cdot\nabla \mathbb{F}=\nabla u\mathbb{F}.
\end{cases}
\end{align*}
The mathematical study of the Oldroyd model has attracted considerable attention. Hu and Wang \cite{Hu-Wang2010} established the local existence of strong solutions. The global well-posedness theory for small initial data has been extensively developed; we refer the reader to \cite{Qian-Zhang2010,Hu-Wang2011,Qian2011,Lin2012,Hu-Wang2012,Hu-Wu2013,Li-Wei-Yao2016,Hu2018,Pan-Jiang2019,Ishigaki2020,Bai-Zhang2023} and the references therein for the foundational theory. Nevertheless, the question of global existence and regularity of weak solutions for large initial data remains open even in two dimensions.

If we consider only one fluid in the plasma, system \eqref{1.1} reduces to the unipolar elastic Navier-Stokes-Poisson system:
\begin{align*}
\begin{cases}
\rho_{t} +\diver (\rho u)=0,\\
(\rho u)_t+\diver (\rho u\otimes u)+\nabla p=\mu\Delta u+(\mu+\lambda)\nabla \diver  u+c^2\diver (\rho \mathbb{F}\mathbb{F}^{\top})+\rho\nabla\phi,\\
\mathbb{F}_{t}+u\cdot\nabla \mathbb{F}=\nabla u\mathbb{F},\\
\Delta \phi=\rho-\bar{\rho},
\end{cases}
\end{align*}
where the electrostatic force is driven by the deviation of the density from a fixed background, and the linearized density satisfies a damped wave equation containing a zeroth-order term of plasma-frequency type. The electric field thus acts as a direct restoring mechanism on the density of the single fluid. For studies of this system, see \cite{TWW2020,WW2021,WSWZ2022,WW2023} and the references therein.

If the deformation effect is neglected, the system \eqref{1.1} reduces to the bipolar Navier-Stokes-Poisson (BNSP) system. In the multi-dimensional setting, Li et al. \cite{Li-Yang-Zou2009}, Zou \cite{Zou2011}, and Wu and Wang \cite{Wu-Wang2017} established the global existence and optimal decay rates of classical solutions near a constant equilibrium through a detailed analysis of Green's function of the linearized equations; Wang and Xu \cite{Wang-Xu2014} derived the $L^2$ decay rates by the long-wave and short-wave decomposition. It is worth emphasizing that in \cite{Li-Yang-Zou2009,Wu-Wang2017,Zou2011}, the viscosity coefficients of the two fluids are assumed to be equal. Under this assumption, the BNSP system can be reformulated, via a linear combination, into a Navier-Stokes subsystem and a unipolar Navier-Stokes-Poisson (UNSP) subsystem, which are however coupled through nonlinear terms. When the viscosities are unequal, this diagonalization breaks down. Recently, Wu et al. \cite{Wu-Zhang-Zhang2022} proved global existence for the BNSP system with unequal viscosities when the initial perturbation is small in $H^3(\mathbb{R}^3)$; under the additional smallness of the data in the negative Sobolev space $\dot{H}^{-s}$ for some $s\in [\frac12,\frac32)$ or  the negative Besov space $\dot{B}^{-s}_{2,\infty}$ for some
$s\in(\frac12,\frac32]$, they also obtained the decay estimates
$$
\|\nabla^\ell(\rho_{1}-1,u_{1},\rho_{2}-1,u_{2}, \nabla\phi)(t)\|_{H^{N-\ell}}\leq C_0 (1+t)^{-\frac{\ell+s}{2}}, \quad \ell=0,1,\dots,N-1.
$$
Subsequently, Chen et al. \cite{Chen-Wu-Zhang2023}, assuming the initial perturbation to be small in $H^l(\mathbb{R}^3)\cap L^1(\mathbb{R}^3)$ with $l\geq3$, obtained the optimal decay rates for the solution to the Cauchy problem and all its spatial derivatives by using the div-curl decomposition, a decomposition into low and high
frequencies, spectral analysis, and energy estimates.

Despite the aforementioned progress on the BNSP system, the full viscoelastic two-fluid model \eqref{1.1} remains largely unexplored due to its non-conservative structure and the complex interaction of the two fluids through the electric field. The presence of the deformation gradients $\mathbb{F}_{\pm}$ introduces additional nonlinearity and coupling, significantly complicating the analysis of global well-posedness and asymptotic behavior. The main objective of this paper is to obtain the optimal decay rates of the solution to the Cauchy problem \eqref{1.1} and of all its spatial derivatives, without any restriction on the viscosities (i.e., allowing both equal and unequal viscosities). Moreover, the estimate \eqref{1.6} shows that the density difference decays one-half order faster than the general unknowns, while each individual density still decays at the heat-kernel rate \eqref{1.5}. This ``two modes, two rates'' picture quantifies how the bipolar Poisson coupling selectively accelerates the charge-imbalance mode, and extends the characteristic BNSP phenomenon \cite{Chen-Wu-Zhang2023,Li-Yang-Zou2009,Wu-Zhang-Zhang2022} to fluids with elastic response.

Before stating our results, we introduce the notations and conventions employed in this paper. We use $a\lesssim b$ if $a\leq Cb$ for a uniform constant $C>0$. We write $a\sim b$ if $a\lesssim b$ and $b\lesssim a$. We denote by $C_0$ a constant that depends on the initial data. We define the gradient operator $\na=\pa_{x}=(\pa_{x_1},\pa_{x_2},\pa_{x_3})^{T}$ where $\na_i=\pa_{x_i}$ $(i=1,2,3)$. For simplicity, we write
\begin{align*}
  \|\nabla^l(f,g)\|_{X}:= \|\nabla^lf\|_{X}+\|\nabla^lg\|_{X},
\end{align*}
where $\nabla^l=\pa^l_x$ with an integer $l\geq0$ represents the usual spatial derivatives of order $l$ and $X$ is a normed space. When $l<0$ or $l$
is not a positive integer, $\nabla^l$ stands for $\Lambda^l$ defined by
\begin{align*}
\Lambda^lf:=\mathscr{F}^{-1}(|\xi|^l\mathscr{F}f),
\end{align*}
where $\mathscr{F}$ is the usual Fourier transform operator and $\mathscr{F}^{-1}$ is its inverse. For $s\in\mathbb{R}$, let $\dot{H}^s(\mathbb{R}^3)$ denote the homogeneous Sobolev space with norm $\|\cdot\|_{\dot{H}^s}$ defined by $\|f\|_{\dot{H}^s}:=\|\Lambda^sf\|_{L^2}$. We denote by
$H^N(\mathbb{R}^3)$, $N\in\mathbb{Z}$ the usual Sobolev spaces with norm $\|\cdot\|_{H^N}$, and $L^p(\mathbb{R}^3)$, $1\leq p\leq\infty$ the usual Lebesgue spaces with norm $\|\cdot\|_{L^p}$. We use $\dot{B}^s_{2,\infty}(\mathbb{R}^3)$, $s\in\mathbb{R}$ to denote the homogeneous Besov spaces with norm $\|\cdot\|_{\dot{B}^s_{2,\infty}}$ defined by
\begin{align*}
 \|f\|_{\dot{B}^s_{2,\infty}} :=\sup_{j\in\mathbb{Z}}2^{sj}\|\dot{\Delta}_jf\|_{L^2},
\end{align*}
where $\dot{\Delta}_jf$ denotes the $j$-th homogeneous Littlewood-Paley block for $f$; see \cite{Bahouri-Chemin-Danchin2011} for details.

The following theorem establishes global existence and uniqueness and describes the large-time behavior of solutions.
\begin{Theorem}\label{th1.1}
Let $(\rho_{0\pm}-1, u_{0\pm}, \mathbb{F}_{0\pm}-\mathbb{I})\in H^N(\mathbb{R}^{3})$ for an integer $N\geq2$ and $\nabla\phi_0\in L^2(\mathbb{R}^{3})$ with
\begin{align}\label{id}
\diver (\rho_{0\pm}\mathbb{F}_{0\pm}^{\top})=0,\quad \mathbb{F}^{lk}_{0\pm}\nabla_l\mathbb{F}^{ij}_{0\pm}=\mathbb{F}^{lj}_{0\pm}\nabla_l\mathbb{F}^{ik}_{0\pm},\quad
\Delta\phi_0=\rho_{0-}-\rho_{0+}.
\end{align}
Then there exists a sufficiently small constant $\delta_0>0$ such that if
\begin{align*}
\|(\rho_{0\pm}-1, u_{0\pm}, \mathbb{F}_{0\pm}-\mathbb{I})\|_{H^{2}}+\|\nabla\phi_0\|_{L^{2}}\leq\delta_0, \quad\text{for} \quad N=2,
\end{align*}
or
\begin{align*}
\|(\rho_{0\pm}-1, u_{0\pm}, \mathbb{F}_{0\pm}-\mathbb{I})\|_{H^{3}}+\|\nabla\phi_0\|_{L^{2}}\leq\delta_0, \quad\text{for} \quad N\geq3,
\end{align*}
the Cauchy problem \eqref{1.1}--\eqref{1.1'} has a unique global solution $(\rho_{\pm}-1, u_{\pm}, \mathbb{F}_{\pm}-\mathbb{I}, \nabla\phi)$ satisfying for all $t\geq0$,
\begin{align}\label{1.2}
&\|(\rho_{\pm}-1,u_{\pm},\mathbb{F}_{\pm}-\mathbb{I},\nabla\phi)(t)\|_{H^N}^2+\int_{0}^t\left(\|\nabla u_{\pm}(\tau)\|_{H^{N}}^2+\|\Delta\phi(\tau)\|_{H^{N-1}}^2+\|\nabla (\rho_{\pm},\mathbb{F}_{\pm})(\tau)\|_{H^{N-1}}^2\right)\,d\tau\nonumber\\
&\qquad\lesssim\|(\rho_{0\pm}-1, u_{0\pm}, \mathbb{F}_{0\pm}-\mathbb{I}, \nabla\phi_0)\|_{H^{N}}^2.
\end{align}
Moreover, if $(\rho_{0\pm}-1, u_{0\pm}, \mathbb{F}_{0\pm}-\mathbb{I}, \nabla\phi_0)\in \dot{H}^{-s}$ for some $s\in [0,\frac32)$ or  $(\rho_{0\pm}-1, u_{0\pm}, \mathbb{F}_{0\pm}-\mathbb{I}, \nabla\phi_0)\in \dot{B}^{-s}_{2,\infty}$ for some
$s\in(0,\frac32]$, for all $t>0$,
\begin{align}\label{1.3}
 \|(\rho_{\pm}-1,u_{\pm}, \mathbb{F}_{\pm}-\mathbb{I},\nabla\phi)(t)\|_{\dot{H}^{-s}}\leq C_0,
\end{align}
or
\begin{align}\label{1.4}
 \|(\rho_{\pm}-1,u_{\pm}, \mathbb{F}_{\pm}-\mathbb{I},\nabla\phi)(t)\|_{\dot{B}^{-s}_{2,\infty}}\leq C_0.
\end{align}
Also,  the solution $(\rho_{\pm}-1, u_{\pm}, \mathbb{F}_{\pm}-\mathbb{I}, \nabla\phi)$ satisfies the following decay results:
\begin{align}\label{1.5}
\|\nabla^\ell(\rho_{\pm}-1,u_{\pm}, \mathbb{F}_{\pm}-\mathbb{I},\nabla\phi)(t)\|_{H^{N-\ell}}\leq C_0 (1+t)^{-\frac{\ell+s}{2}}, \quad \ell=0,1,\dots,N-1,
\end{align}
and                                                                                                                                                 \begin{align}\label{1.6}
\|\nabla^{\ell}(\rho_{-}-\rho_{+})(t)\|_{H^{N-\ell-1}}\leq C_0 (1+t)^{-\frac{\ell+1+s}{2}}, \quad \ell=0,1,\dots,N-2.
\end{align}
If, in addition, $s\geq1$, \eqref{1.5} and \eqref{1.6} hold for $\ell=N$ and $\ell=N-1,$ respectively.
\end{Theorem}

\begin{Remark}
Owing to the electrostatic field, the density difference $\rho_{-}-\rho_{+}$ gains an extra factor of $(1+t)^{-\frac{1}{2}}$ in \eqref{1.6} relative to the decay rate for each density perturbation in \eqref{1.5}.
\end{Remark}

\begin{Remark}
The decay rates \eqref{1.6} for $\rho_{-}-\rho_{+}$ and in \eqref{1.5} for $(u_{\pm},\mathbb{F}_{\pm}-\mathbb{I},\nabla\phi)$ are optimal in the sense that they coincide with those for the linearized system.
\end{Remark}

\begin{Remark}
For $s>0$, $\dot{H}^{-s}\hookrightarrow\dot{B}_{2,\infty}^{-s}$, the embedding shows that the Besov space assumption is weaker than the corresponding Sobolev space assumption and thus allows a broader class of initial data. The $s$-ranges have union exactly $[0,\tfrac{3}{2}]$; the endpoints are handled by two different mechanisms: $s=0$ by the $L^{2}$ energy framework (Sobolev), $s=3/2$ by the critical Besov framework; the overlap is automatically connected by the embedding. This ``Sobolev handles the non-critical part, Besov handles the critical part" arrangement is a typical structure in the critical regularity theory of fluid dynamics equations.
\end{Remark}

In view of the $L^p-$type inequality in homogeneous Sobolev/Besov spaces (see Lemmas \ref{leA.2}--\ref{leA.3}), Theorem \ref{th1.1} implies the following $L^p-L^2$
optimal decay estimates:
\begin{Corollary}\label{co1.1}
Under the assumptions of Theorem \ref{th1.1}, except with $\dot H^{-s}$ or $\dot B_{2,\infty}^{-s}$ replaced with $(\rho_{0\pm}-1, u_{0\pm}, \mathbb{F}_{0\pm}-\mathbb{I}, \nabla\phi_0) \in L^p(\mathbb{R}^{3})$ for some $p \in [1,2]$, we have
\begin{equation}\label{cor1.1}
\|\nabla^\ell(\rho_{\pm}-1,u_{\pm}, \mathbb{F}_{\pm}-\mathbb{I},\nabla\phi)(t)\|_{L^{2}}\leq C_0 (1+t)^{-\frac{\ell+s_p}{2}}, \quad \ell=0,1,\dots,N-1,
\end{equation}
and                                                                                                                                                 \begin{align}\label{cor1.2}
\|\nabla^{\ell}(\rho_{-}-\rho_{+})(t)\|_{L^{2}}\leq C_0 (1+t)^{-\frac{\ell+1+s_p}{2}}, \quad \ell=0,1,\dots,N-2.
\end{align}
The number $s_p$ is defined by
\[
s_p := 3\left(\frac{1}{p} - \frac{1}{2}\right).
\]
Moreover, if $p \in [1,6/5],$ \eqref{cor1.1} and \eqref{cor1.2} hold for $\ell=N$ and $\ell=N-1,$ respectively.
\end{Corollary}



\section{Preliminaries and Reformulation}\label{se1}
\subsection{Preliminaries}
We list some useful lemmas for later sections. First,
we recall the Gagliardo-Nirenberg-Sobolev inequality.
\begin{Lemma}\label{leA.1}
Let $0\leq \gamma,\alpha\leq \beta$ and $2\leq p\leq\infty$. Then we have
\begin{align*}
\|\nabla^{\gamma}f\|_{L^p}\lesssim \|\nabla^{\alpha}f\|_{L^2}^{1-\sigma}\|\nabla^{\beta}f\|_{L^2}^{\sigma},
\end{align*}
where $0\leq\sigma\leq1$ and $\gamma$ satisfies
\begin{align*}
  \frac{\gamma}{3}-\frac1p=\left(\frac{\alpha}{3}-\frac{1}{2}\right)(1-\sigma)+\left(\frac{\beta}{3}-\frac{1}{2}\right)\sigma.
\end{align*}
Here, when $p=\infty$, we require that $0<\sigma<1$.
\end{Lemma}
\begin{proof}
See Theorem (p.125) in \cite{Nirenberg1959}.
\end{proof}

Next, we introduce the following elementary inequality and commutator estimates.
\begin{Lemma}\label{leA.6}
(i) Let $f(n)$ be a smooth function of $n$ with bounded derivatives of any order. If $\|n\|_{L^{\infty}}\leq1$, for any integer $k\geq0$ and $p\geq2,$
\begin{align*}
  \|\nabla^kf(n)\|_{L^{p}}\leq C(k)\|\nabla^kn\|_{L^{p}}.
\end{align*}
(ii) Let $f(n,q)$ be a smooth function of $(n,q)$ with bounded derivatives of any order. If $\|(n,q)\|_{L^{\infty}}\leq1$, for any integer $k\geq0$ and $p\geq2,$
\begin{align*}
  \|\nabla^kf(n,q)\|_{L^{p}}\leq C(k)\|\nabla^k(n,q)\|_{L^{p}}.
\end{align*}
\end{Lemma}
\begin{proof}
See Lemma A.2 and Corollary A.3 in \cite{Wang-Liu-Tan2017}.
\end{proof}
\begin{Lemma}\label{leA.7}
Let $m\geq1$ be an integer and define the commutator
\[[\nabla^m, f]g=\nabla^m(fg)-f\nabla^m g.\]
Then we have
\begin{align*}
  \|[\nabla^m,f]g\|_{L^{p}}\lesssim\|\nabla f\|_{L^{p_{1}}}\|\nabla^{m-1}g\|_{L^{p_{2}}}+\|\nabla^m f\|_{L^{p_{3}}}\|g\|_{L^{p_{4}}},
\end{align*}
and for $m\geq0$,
\begin{align*}
  \|\nabla^m(fg)\|_{L^{p}}\lesssim\|f\|_{L^{p_{1}}}\|\nabla^{m}g\|_{L^{p_{2}}}+\|\nabla^m f\|_{L^{p_{3}}}\|g\|_{L^{p_{4}}},
\end{align*}
where $p, p_1, p_{2}, p_{3}, p_4\in[1,+\infty]$ and
\begin{align*}
  \frac{1}{p}=\frac{1}{p_{1}}+\frac{1}{p_{2}}=\frac{1}{p_{3}}+\frac{1}{p_{4}}.
\end{align*}
\end{Lemma}
\begin{proof}
See Lemma 3.4 (p.129) in \cite{Majda-Bertozzi2002}.
\end{proof}

We stress that the Hardy-Littlewood-Sobolev theorem implies the following $L^p$-type inequality.

\begin{Lemma}\label{leA.2}
Let $1<p\leq2$ and $\frac{1}{2}+\frac{s}{3}=\frac{1}{p}$. Then $0\leq s<\frac{3}{2}$ and

\begin{align*}
\|f\|_{\dot{H}^{-s}}\lesssim\|f\|_{L^p}.
\end{align*}
\end{Lemma}
\begin{proof}
See Theorem 1 (p.119) in \cite{Stein1970}.
\end{proof}
For homogeneous Besov spaces, we now present the following $L^p$-type inequality.
\begin{Lemma}\label{leA.3}
Let $1\leq p<2$ and $\frac{1}{2}+\frac{s}{3}=\frac{1}{p}$. Then $0<s\leq\frac{3}{2}$ and
\begin{align*}
\|f\|_{\dot{B}^{-s}_{2,\infty}}\lesssim\|f\|_{L^p}.
\end{align*}
\end{Lemma}
\begin{proof}
See Lemma 4.1 in \cite{Sohinger-Strain2014}.
\end{proof}

We present the Sobolev and Besov interpolations.
\begin{Lemma}\label{leA.4}
Let $s\geq0$ and $l\geq0$. Then one has
\begin{align*}
  \|\nabla^lf\|_{L^2}\leq \|\nabla^{l+1}f\|_{L^2}^{1-\theta}\|f\|_{\dot{H}^{-s}}^{\theta},
\end{align*}
where $\theta=\frac{1}{l+1+s}$.
\end{Lemma}
\begin{proof}
It follows directly from Parseval's theorem and H\"{o}lder's inequality.
\end{proof}
\begin{Lemma}\label{leA.5}
Let $s>0$ and $l\geq0$. Then one has
\begin{align*}
  \|\nabla^lf\|_{L^2}\leq \|\nabla^{l+1}f\|_{L^2}^{1-\theta}\|f\|_{\dot{B}^{-s}_{2,\infty}}^{\theta},
\end{align*}
where $\theta=\frac{1}{l+1+s}$.
\end{Lemma}
\begin{proof}
See Lemma 4.2 in \cite{Sohinger-Strain2014}.
\end{proof}

Lastly, we state two important identities.
\begin{Lemma}\label{leA.8}
Assume that $(\rho_{\pm}, u_{\pm}, \mathbb{F}_{\pm}, \nabla\phi)$ solves \eqref{1.1} and the initial data satisfy \eqref{id}. Then the following identities hold for all $t\geq0$:
\begin{align}\label{id-1}
\diver (\rho_{\pm} \mathbb{F}_{\pm}^{\top})(t)=0,
\end{align}
and
\begin{align}\label{id-2}
\mathbb{F}_{\pm}^{lk}(t)\nabla_l\mathbb{F}_{\pm}^{ij}(t)=\mathbb{F}_{\pm}^{lj}(t)\nabla_l\mathbb{F}_{\pm}^{ik}(t),
\end{align}
where Einstein's summation convention is used.
\end{Lemma}
\begin{proof}
See \cite{Hu-Wang2011,Qian-Zhang2010}.
\end{proof}

\subsection{Reformulation}

To prove Theorem \ref{th1.1}, we need several energy estimates for $n_{\pm},u_{\pm},\mathbb{E}_{\pm}$ and $\nabla\phi.$ To this end, we reformulate the original problem \eqref{1.1}.
It follows from \eqref{id-1} that the $i$-th component of $\diver (\rho_{\pm} \mathbb{F}_{\pm}\mathbb{F}_{\pm}^{\top})$ is given by
$$\nabla_{j}(\rho_{\pm} \mathbb{F}_{\pm}^{ik}\mathbb{F}_{\pm}^{jk})=\mathbb{F}_{\pm}^{ik}\nabla_{j}(\rho_{\pm} \mathbb{F}_{\pm}^{jk})+\rho_{\pm} \mathbb{F}_{\pm}^{jk}\nabla_{j}\mathbb{F}_{\pm}^{ik}=\rho_{\pm} \mathbb{F}_{\pm}^{jk}\nabla_{j}\mathbb{F}_{\pm}^{ik}.$$
Without loss of generality, we set $c_{\pm}=1$ and introduce the perturbations
\[n_{\pm}(x,t):=\rho_{\pm}(x,t)-1,\ u_{\pm}(x,t):=u_{\pm}(x, t),\ \mathbb{E}_{\pm}(x,t):=\mathbb{F}_{\pm}(x, t)-\mathbb{I},\ \phi(x,t):=\phi(x,t).\]
Thus, we can rewrite the Cauchy problem \eqref{1.1}--\eqref{1.1'} into the following perturbation form:
\begin{align}\label{2.1}
\begin{cases}
n_{-t}+\diver  u_{-}=-n_{-}\diver u_{-}-u_{-}\cdot\nabla n_{-},\\
u_{-t}^i-\mu_{-}\Delta u_{-}^i-(\mu_{-}+\lambda_{-})\nabla_i\diver  u_{-}+\nabla_in_{-}-\nabla_j\mathbb{E}_{-}^{ij}-\nabla_i\phi\\
\quad=\mathbb{E}_{-}^{jk}\nabla_j\mathbb{E}_{-}^{ik}-\tfrac{n_{-}}{1+n_{-}}(\mu_{-}\Delta u_{-}^i+(\mu_{-}+\lambda_{-})\nabla_i\diver  u_{-})-u_{-}\cdot \nabla u_{-}^i+f_{-}(n_{-})\nabla_{i}n_{-},\ i=1,2,3,\\
\mathbb{E}_{-t}-\nabla u_{-}=\nabla u_{-}\mathbb{E}_{-}-u_{-}\cdot\nabla \mathbb{E}_{-},\\
n_{+t}+\diver  u_{+}=-n_{+}\diver u_{+}-u_{+}\cdot\nabla n_{+},\\
u_{+t}^i-\mu_{+}\Delta u_{+}^i-(\mu_{+}+\lambda_{+})\nabla_i\diver  u_{+}+\nabla_in_{+}-\nabla_j\mathbb{E}_{+}^{ij}+\nabla_i\phi\\
\quad=\mathbb{E}_{+}^{jk}\nabla_j\mathbb{E}_{+}^{ik}-\tfrac{n_{+}}{1+n_{+}}(\mu_{+}\Delta u_{+}^i+(\mu_{+}+\lambda_{+})\nabla_i\diver  u_{+})-u_{+}\cdot \nabla u_{+}^i+f_{+}(n_{+})\nabla_{i}n_{+},\ i=1,2,3,\\
\mathbb{E}_{+t}-\nabla u_{+}=\nabla u_{+}\mathbb{E}_{+}-u_{+}\cdot\nabla \mathbb{E}_{+},\\
\Delta \phi=n_{-}-n_{+},\\
(n_{-}, u_{-}, \mathbb{E}_{-}, n_{+}, u_{+}, \mathbb{E}_{+})(x,t)|_{t=0}=(n_{-0}, u_{-0}, \mathbb{E}_{-0}, n_{+0}, u_{+0}, \mathbb{E}_{+0})(x),\\
(n_{-}, u_{-}, \mathbb{E}_{-}, n_{+}, u_{+}, \mathbb{E}_{+},\phi)(x,t)\to(0, 0, 0, 0, 0, 0, 0),\ |x|\to\infty,
\end{cases}
\end{align}
where
\begin{align*}
f_{\pm}(n_{\pm}):=1-\frac{p_{\pm}^{\prime}(1+n_{\pm})}{1+n_{\pm}}.
\end{align*}

\section{Energy estimates}\label{se2}

Based on the assumptions of Theorem \ref{th1.1}, we will derive the energy estimates of solutions to \eqref{2.1}. We first derive the energy estimates for $n_{\pm},u_{\pm},\mathbb{E}_{\pm}$ and $\nabla\phi.$
\begin{Lemma}\label{le3.1}
Suppose that
\begin{align*}
\|(n_{\pm},u_{\pm},\mathbb{E}_{\pm})\|_{H^2}+\|\nabla\phi\|_{L^2}\leq\delta\ll1 \quad\text{for} \quad N=2,
\end{align*}
or
\begin{align*}
\|(n_{\pm},u_{\pm},\mathbb{E}_{\pm})\|_{H^3}+\|\nabla\phi\|_{L^2}\leq\delta\ll1 \quad\text{for} \quad N\geq3.
\end{align*}
Then, for $0\leq \ell\leq N-1$, it
holds
\begin{align}\label{3.1}
\frac{d}{dt}\|\nabla^{\ell}(n_{\pm},u_{\pm},\mathbb{E}_{\pm},\nabla\phi)\|_{L^2}^{2}+C\|\nabla^{\ell+1}u_{\pm}\|_{L^2}^{2}\lesssim \delta\|\nabla^{\ell+1}(n_{\pm},\mathbb{E}_{\pm},\nabla\phi)\|_{L^2}^{2}.
\end{align}
\end{Lemma}
\begin{proof}

For $0\leq \ell\leq N-1$. Applying the operator $\nabla^{\ell}$ to Eqs. $\eqref{2.1}_{1}$--$\eqref{2.1}_{6}$ and taking the $L^2$ inner product of resulting identities with $\nabla^{\ell}n_{-}, \nabla^{\ell}u^i_{-}, \nabla^{\ell}\mathbb{E}_{-}, \nabla^{\ell}n_{+}, \nabla^{\ell}u^i_{+}, \nabla^{\ell}\mathbb{E}_{+}$, respectively, summing them up, we obtain
\begin{align}\label{3.6}
 \frac{1}{2}&\frac{d}{dt}\int_{\mathbb{R}^3}|\nabla^{\ell}n_{\pm}|^2+|\nabla^{\ell}u_{\pm}|^2+|\nabla^{\ell}\mathbb{E}_{\pm}|^2\,dx\nonumber\\
 &+\int_{\mathbb{R}^3}\mu_{\pm}|\nabla^{\ell+1} u_{\pm}|^2+(\mu_{\pm}+\lambda_{\pm})|\nabla^{\ell}\diver u_{\pm}|^2-\nabla^{\ell}(\nabla_{i}\phi)\cdot \nabla^{\ell}(u^{i}_{-}-u^{i}_{+})\,dx\nonumber\\
 &=\int_{\mathbb{R}^3}\nabla^{\ell}(-n_{\pm}\diver u_{\pm}-u_{\pm}\cdot\nabla n_{\pm})\cdot \nabla^{\ell}n_{\pm}\,dx
 +\int_{\mathbb{R}^3}\nabla^{\ell}(\nabla u_{\pm}\mathbb{E}_{\pm}-u_{\pm}\cdot\nabla \mathbb{E}_{\pm}): \nabla^{\ell}\mathbb{E}_{\pm}\,dx\nonumber\\
 &\quad+\int_{\mathbb{R}^3}\nabla^{\ell}\left[\mathbb{E}^{jk}_{\pm}\nabla_j\mathbb{E}^{ik}_{\pm}-u_{\pm}\cdot\nabla u^i_{\pm}+f_{\pm}(n_{\pm})\nabla_{i}n_{\pm}-\tfrac{n_{\pm}}{1+n_{\pm}}(\mu_{\pm}\Delta u^i_{\pm}+(\mu_{\pm}+\lambda_{\pm})\nabla_i\diver u_{\pm})\right]\cdot \nabla^{\ell}u^i_{\pm}\,dx\nonumber\\
 &:=J_{1}+J_{2}+J_{3}.
\end{align}
We estimate the right-hand side of \eqref{3.6} term by term. For the term $J_{1},$ applying H\"{o}lder's inequality, Sobolev's inequality, Lemma \ref{leA.1} and Lemma \ref{leA.7} yields
\begin{align}\label{3.7}
 J_{1}&=\int_{\mathbb{R}^3}\nabla^{\ell}(-n_{\pm}\diver u_{\pm}-u_{\pm}\cdot\nabla n_{\pm})\cdot \nabla^{\ell}n_{\pm}\,dx\nonumber\\
 &\lesssim
 \|\nabla^{\ell}(n_{\pm}\diver u_{\pm})\|_{L^{\frac{6}{5}}}\|\nabla^{\ell}n_{\pm}\|_{L^{6}}+\|\nabla^{\ell}(u_{\pm}\cdot\nabla n_{\pm})\|_{L^{\frac{6}{5}}}\|\nabla^{\ell}n_{\pm}\|_{L^{6}}\nonumber\\
 &\lesssim(\|n_{\pm}\|_{L^{3}}\|\nabla^{\ell+1}u_{\pm}\|_{L^{2}}+\|\nabla u_{\pm}\|_{L^{3/2}}\|\nabla^{\ell}n_{\pm}\|_{L^{6}})\|\nabla^{\ell}n_{\pm}\|_{L^{6}}\nonumber\\
 &+(\|u_{\pm}\|_{L^{3}}\|\nabla^{\ell+1}n_{\pm}\|_{L^{2}}+\|\nabla n_{\pm}\|_{L^{3/2}}\|\nabla^{\ell}u_{\pm}\|_{L^{6}})\|\nabla^{\ell}n_{\pm}\|_{L^{6}}\nonumber\\
 &\lesssim(\|n_{\pm}\|_{H^{1}}\|\nabla^{\ell+1}u_{\pm}\|_{L^{2}}+\|u_{\pm}\|_{H^{2}}\|\nabla^{\ell+1}n_{\pm}\|_{L^{2}})\|\nabla^{\ell+1}n_{\pm}\|_{L^{2}}\nonumber\\
 &+(\|u_{\pm}\|_{H^{1}}\|\nabla^{\ell+1}n_{\pm}\|_{L^{2}}+\|n_{\pm}\|_{H^{2}}\|\nabla^{\ell+1}u_{\pm}\|_{L^{2}})\|\nabla^{\ell+1}n_{\pm}\|_{L^{2}}\nonumber\\
 &\lesssim\delta\|\nabla^{\ell+1}(n_{\pm},u_{\pm})\|_{L^{2}}^2,
\end{align}
with
\begin{align*}
&\|\nabla^{\ell}n_{\pm}\|_{L^{6}}\lesssim\|\nabla^{\ell+1}n_{\pm}\|_{L^{2}};\nonumber\\
 &\|\nabla^{\ell}u_{\pm}\|_{L^{6}}\lesssim\|\nabla^{\ell+1}u_{\pm}\|_{L^{2}};\nonumber\\
 &\|n_{\pm}\|_{L^{3}}\lesssim\|n_{\pm}\|_{L^{2}}^{1/2}\|\nabla n_{\pm}\|_{L^{2}}^{1/2}\lesssim\|n_{\pm}\|_{H^{1}}\leq\delta;\nonumber\\
 &\|u_{\pm}\|_{L^{3}}\lesssim\|u_{\pm}\|_{L^{2}}^{1/2}\|\nabla u_{\pm}\|_{L^{2}}^{1/2}\lesssim\|u_{\pm}\|_{H^{1}}\leq\delta;\nonumber\\
 &\|\nabla n_{\pm}\|_{L^{3/2}}\lesssim\|n_{\pm}\|_{L^{2}}^{3/4}\|\nabla^2 n_{\pm}\|_{L^{2}}^{1/4}\lesssim\|n_{\pm}\|_{H^{2}}\leq\delta;\nonumber\\
 &\|\nabla u_{\pm}\|_{L^{3/2}}\lesssim\|u_{\pm}\|_{L^{2}}^{3/4}\|\nabla^2 u_{\pm}\|_{L^{2}}^{1/4}\lesssim\|u_{\pm}\|_{H^{2}}\leq\delta.
\end{align*}
In the same way, we obtain                                                                                                                        \begin{align}\label{3.14}
J_{2}=\int_{\mathbb{R}^3}\nabla^{\ell}(\nabla u_{\pm}\mathbb{E}_{\pm}-u_{\pm}\cdot\nabla \mathbb{E}_{\pm}):\nabla^{\ell}\mathbb{E}_{\pm}\,dx\lesssim\delta\|\nabla^{\ell+1}(u_{\pm},\mathbb{E}_{\pm})\|_{L^2}^2,
\end{align}
and
\begin{align*}
J_{31}=\int_{\mathbb{R}^3}\nabla^{\ell}[\mathbb{E}^{jk}_{\pm}\nabla_j\mathbb{E}^{ik}_{\pm}-u_{\pm}\cdot\nabla u^i_{\pm}+f_{\pm}(n_{\pm})\nabla_{i}n_{\pm}]\cdot \nabla^{\ell}u^i_{\pm}\,dx\lesssim\delta\|\nabla^{\ell+1}(n_{\pm},u_{\pm},\mathbb{E}_{\pm})\|_{L^2}^2.
\end{align*}
For the term $J_{32}$, we have, by H\"{o}lder's inequality and Lemmas \ref{leA.1}--\ref{leA.7}, that                                                                                                                                   \begin{align*}
 J_{32}&=-\int_{\mathbb{R}^3}\nabla^{\ell}[\tfrac{n_{\pm}}{1+n_{\pm}}(\mu_{\pm}\Delta u^i_{\pm}+(\mu_{\pm}+\lambda_{\pm})\nabla_i\diver u_{\pm})]\cdot \nabla^{\ell}u^i_{\pm}\,dx\nonumber\\
 &=-\int_{\mathbb{R}^3}\nabla^{\ell}[\mu_{\pm}\diver(\tfrac{n_{\pm}}{1+n_{\pm}}\nabla u^i_{\pm})]\cdot\nabla^{\ell}u^i_{\pm}\,dx
 +\int_{\mathbb{R}^3}\nabla^{\ell}[\mu_{\pm}\nabla(\tfrac{n_{\pm}}{1+n_{\pm}})\nabla u^i_{\pm}]\cdot\nabla^{\ell}u^i_{\pm}\,dx\nonumber\\
 &\quad-\int_{\mathbb{R}^3}\nabla^{\ell}[(\mu_{\pm}+\lambda_{\pm})\nabla_{i}(\tfrac{n_{\pm}}{1+n_{\pm}}\diver u_{\pm})]\cdot\nabla^{\ell}u^i_{\pm}\,dx
 +\int_{\mathbb{R}^3}\nabla^{\ell}[(\mu_{\pm}+\lambda_{\pm})\nabla_{i}(\tfrac{n_{\pm}}{1+n_{\pm}})\diver u_{\pm}]\cdot\nabla^{\ell}u^i_{\pm}\,dx\nonumber\\
 &=\int_{\mathbb{R}^3}\nabla^{\ell}[\mu_{\pm}(\tfrac{n_{\pm}}{1+n_{\pm}}\nabla u^i_{\pm})]\cdot\nabla^{\ell+1}u^i_{\pm}\,dx
 +\int_{\mathbb{R}^3}\nabla^{\ell}[\mu_{\pm}\nabla(\tfrac{n_{\pm}}{1+n_{\pm}})\nabla u^i_{\pm}]\cdot\nabla^{\ell}u^i_{\pm}\,dx\nonumber\\
 &\quad+\int_{\mathbb{R}^3}\nabla^{\ell}[(\mu_{\pm}+\lambda_{\pm})(\tfrac{n_{\pm}}{1+n_{\pm}}\diver u_{\pm})]\cdot\nabla^{\ell}\nabla_{i}u^i_{\pm}\,dx
 +\int_{\mathbb{R}^3}\nabla^{\ell}[(\mu_{\pm}+\lambda_{\pm})\nabla_{i}(\tfrac{n_{\pm}}{1+n_{\pm}})\diver u_{\pm}]\cdot\nabla^{\ell}u^i_{\pm}\,dx\nonumber\\
 &\lesssim\|\nabla^{\ell}(\tfrac{n_{\pm}}{1+n_{\pm}}\nabla u^i_{\pm})\|_{L^2}\|\nabla^{\ell+1}u_{\pm}\|_{L^2}+\|\nabla^{\ell}[\nabla(\tfrac{n_{\pm}}{1+n_{\pm}})\nabla u^i_{\pm}]\|_{L^{6/5}}\|\nabla^{\ell}u_{\pm}\|_{L^6}\nonumber\\
 &\quad +\|\nabla^{\ell}(\tfrac{n_{\pm}}{1+n_{\pm}}\diver u_{\pm})\|_{L^2}\|\nabla^{\ell+1}u_{\pm}\|_{L^2}+\|\nabla^{\ell}[\nabla_{i}(\tfrac{n_{\pm}}{1+n_{\pm}})\diver u_{\pm}]\|_{L^{6/5}}\|\nabla^{\ell}u_{\pm}\|_{L^6}\nonumber\\
 &\lesssim(\|n_{\pm}\|_{L^\infty}\|\nabla^{\ell+1}u_{\pm}\|_{L^2}+\|\nabla^{\ell}n_{\pm}\|_{L^6}\|\nabla u_{\pm}\|_{L^3})\|\nabla^{\ell+1}u_{\pm}\|_{L^2}\nonumber\\
 &\quad+(\|\nabla^{\ell+1}n_{\pm}\|_{L^2}\|\nabla u_{\pm}\|_{L^3}+\|\nabla n_{\pm}\|_{L^3}\|\nabla^{\ell+1} u_{\pm}\|_{L^2})\|\nabla^{\ell+1}u_{\pm}\|_{L^2}\nonumber\\
 &\lesssim\delta\|\nabla^{\ell+1} (n_{\pm},u_{\pm})\|_{L^2}^2,
\end{align*}
with
\begin{align*}
&\|n_{\pm}\|_{L^{\infty}}\lesssim\|\nabla n_{\pm}\|_{L^2}^{\frac{1}{2}}\|\nabla^2 n_{\pm}\|_{L^2}^{\frac{1}{2}}\lesssim\|\nabla n_{\pm}\|_{H^1}\leq\delta;\nonumber\\
 &\|\nabla n_{\pm}\|_{L^{3}}\lesssim\|\nabla n_{\pm}\|_{L^2}^{\frac{1}{2}}\|\nabla^2 n_{\pm}\|_{L^2}^{\frac{1}{2}}\lesssim\|\nabla n_{\pm}\|_{H^1}\leq\delta;\nonumber\\
 &\|\nabla u_{\pm}\|_{L^{3}}\lesssim\|\nabla u_{\pm}\|_{L^2}^{\frac{1}{2}}\|\nabla^2 u_{\pm}\|_{L^2}^{\frac{1}{2}}\lesssim\|\nabla u_{\pm}\|_{H^1}\leq\delta.
\end{align*}
Therefore, we have
\begin{align}\label{3.19}
J_3=J_{31}+J_{32}\lesssim\delta\|\nabla^{\ell+1}(n_{\pm},u_{\pm},\mathbb{E}_{\pm})\|_{L^2}^2.
\end{align}
We now handle the last term on the left-hand side of \eqref{3.6}. One obtains
\begin{align}\label{3.20}
-&\int_{\mathbb{R}^3}\nabla^{\ell}(\nabla_{i}\phi)\cdot \nabla^{\ell}(u^{i}_{-}-u^{i}_{+})\,dx=\int_{\mathbb{R}^3}\nabla^{\ell}\phi\cdot \nabla^{\ell}\diver (u_{-}-u_{+})\,dx\nonumber\\
 &=-\int_{\mathbb{R}^3}\nabla^{\ell}\phi\cdot \nabla^{\ell}[n_{-t}-n_{+t}+\diver (n_{-}u_{-})-\diver (n_{+}u_{+})]\,dx \nonumber \\
 &=-\int_{\mathbb{R}^3}\nabla^{\ell}\phi\cdot \nabla^{\ell}\partial_t(\Delta\phi)-\nabla^{\ell}(n_{-}u_{-})\cdot\nabla^{\ell}\nabla\phi +\nabla^{\ell}(n_{+}u_{+})\cdot\nabla^{\ell}\nabla\phi \,dx\nonumber\\ &=\frac{1}{2}\frac{d}{dt}\int_{\mathbb{R}^3}|\nabla^{\ell}\nabla\phi|^{2} \,dx
 +\int_{\mathbb{R}^3}\nabla^{\ell}(n_{-}u_{-})\cdot\nabla^{\ell}\nabla\phi -\nabla^{\ell}(n_{+}u_{+})\cdot\nabla^{\ell}\nabla\phi \,dx.
\end{align}
Next, estimate the second term on the last line of \eqref{3.20}. We infer from H\"{o}lder's inequality, Sobolev's inequality, Lemma \ref{leA.1} and Lemma \ref{leA.7} that
\begin{align}\label{3.21}
&\int_{\mathbb{R}^3}\nabla^{\ell}(n_{-}u_{-})\cdot\nabla^{\ell}\nabla\phi -\nabla^{\ell}(n_{+}u_{+})\cdot\nabla^{\ell}\nabla\phi \,dx\nonumber\\
&\lesssim\|\nabla^{\ell}\nabla\phi\|_{L^6}(\|\nabla^{\ell}n_{\pm}\|_{L^6}\| u_{\pm}\|_{L^{3/2}}
+\|\nabla^{\ell}u_{\pm}\|_{L^6}\|n_{\pm}\|_{L^{3/2}})\nonumber\\
&\lesssim\delta\|\nabla^{\ell+1}(\nabla\phi,n_{\pm},u_{\pm})\|_{L^2}^2.
\end{align}
From \eqref{3.20}--\eqref{3.21}, we arrive at
\begin{align}\label{3.24}
-\int_{\mathbb{R}^3}\nabla^{\ell}(\nabla_{i}\phi)\cdot \nabla^{\ell}(u^{i}_{-}-u^{i}_{+})\,dx\ge\frac{1}{2}\frac{d}{dt}
\int_{\mathbb{R}^3}|\nabla^{\ell}\nabla\phi|^{2}\,dx-C\delta\|\nabla^{\ell+1}(\nabla\phi,n_{\pm},u_{\pm})\|_{L^{2}}^{2}.
\end{align}
Therefore, \eqref{3.6}--\eqref{3.19} and \eqref{3.24} imply \eqref{3.1} for $0\leq\ell\leq N-1$.
\end{proof}

Secondly, we derive another type of energy estimate for $n_{\pm},u_{\pm},\mathbb{E}_{\pm}$ and $\nabla\phi.$

\begin{Lemma}\label{le3.2}
Assume that
\begin{align*}
\|(n_{\pm},u_{\pm},\mathbb{E}_{\pm})\|_{H^2}+\|\nabla\phi\|_{L^2}\leq\delta\ll1 \quad\text{for} \quad N=2,
\end{align*}
or
\begin{align*}
\|(n_{\pm},u_{\pm},\mathbb{E}_{\pm})\|_{H^3}+\|\nabla\phi\|_{L^2}\leq\delta\ll1 \quad\text{for} \quad N\geq3.
\end{align*}
Then, for $1\leq \ell\leq N$, it
holds
\begin{align}\label{3.25}
\frac{d}{dt}\|\nabla^{\ell}(n_{\pm},u_{\pm},\mathbb{E}_{\pm},\nabla\phi)\|_{L^2}^{2}+C\|\nabla^{\ell+1}u_{\pm}\|_{L^2}^{2}\lesssim \delta\|\nabla^{\ell}(n_{\pm},u_{\pm},\mathbb{E}_{\pm})\|_{L^2}^{2}.
\end{align}
\end{Lemma}
\begin{proof}
Let $1\leq \ell\leq N$. Applying $\nabla^{\ell}$ to Eqs. $\eqref{2.1}_{1}$--$\eqref{2.1}_{6}$ and taking the $L^2$ inner product of resulting identities with $\nabla^{\ell}n_{-}, \nabla^{\ell}u^i_{-}, \nabla^{\ell}\mathbb{E}_{-}, \nabla^{\ell}n_{+}, \nabla^{\ell}u^i_{+}, \nabla^{\ell}\mathbb{E}_{+}$, respectively, summing them up, we have
\begin{align}\label{d3.26}
 \frac{1}{2}&\frac{d}{dt}\int_{\mathbb{R}^3}|\nabla^{\ell}n_{\pm}|^2+|\nabla^{\ell}u_{\pm}|^2+|\nabla^{\ell}\mathbb{E}_{\pm}|^2\,dx\nonumber\\
 & +\int_{\mathbb{R}^3}\mu_{\pm}|\nabla^{\ell+1} u_{\pm}|^2+(\mu_{\pm}+\lambda_{\pm})|\nabla^{\ell}\diver u_{\pm}|^2-\nabla^{\ell}(\nabla_{i}\phi)\cdot \nabla^{\ell}(u^{i}_{-}-u^{i}_{+})\,dx\nonumber\\
 &=\int_{\mathbb{R}^3}\nabla^{\ell}(-n_{\pm}\diver u_{\pm}-u_{\pm}\cdot\nabla n_{\pm})\cdot \nabla^{\ell}n_{\pm}\,dx+\int_{\mathbb{R}^3}\nabla^{\ell}(\nabla u_{\pm}\mathbb{E}_{\pm}-u_{\pm}\cdot\nabla \mathbb{E}_{\pm}): \nabla^{\ell}\mathbb{E}_{\pm}\,dx\nonumber\\
 &\quad+\int_{\mathbb{R}^3}\nabla^{\ell}\left[\mathbb{E}^{jk}_{\pm}\nabla_j\mathbb{E}^{ik}_{\pm}-u_{\pm}\cdot\nabla u^i_{\pm}+f_{\pm}(n_{\pm})\nabla_{i}n_{\pm}-\tfrac{n_{\pm}}{1+n_{\pm}}(\mu_{\pm}\Delta u^i_{\pm}+(\mu_{\pm}+\lambda_{\pm})\nabla_i\diver u_{\pm})\right]\cdot \nabla^{\ell}u^i_{\pm}\,dx\nonumber\\
 &:=I_{1}+I_{2}+I_{3}.
\end{align}
We first estimate the term $I_{1}.$ Applying H\"{o}lder's inequality, Lemma \ref{leA.1} and Lemma \ref{leA.7} yields
\begin{align*}
I_{11}&=\int_{\mathbb{R}^3}\nabla^{\ell}(-n_{\pm}\diver u_{\pm})\cdot \nabla^{\ell}n_{\pm}\,dx\lesssim\|\nabla^{\ell}(n_{\pm}\diver u_{\pm})\|_{L^2}\|\nabla^{\ell}n_{\pm}\|_{L^2}\nonumber\\
 &\lesssim(\|\nabla^{\ell}n_{\pm}\|_{L^2}\|\nabla u_{\pm}\|_{L^\infty}+\|n_{\pm}\|_{L^\infty}\|\nabla^{\ell+1}u_{\pm}\|_{L^2})\|\nabla^{\ell}n_{\pm}\|_{L^2}\nonumber\\
 &\lesssim\delta\|\nabla^{\ell}(n_{\pm},\nabla u_{\pm})\|_{L^2}^2,
\end{align*}
for $2\leq\ell\leq N.$ For $\ell=1,$
\begin{align*}
I_{11}&=\int_{\mathbb{R}^3}\nabla(-n_{\pm}\diver u_{\pm})\cdot \nabla n_{\pm}\,dx\lesssim\|\nabla(n_{\pm}\diver u_{\pm})\|_{L^2}\|\nabla n_{\pm}\|_{L^2}\nonumber\\
 &\lesssim(\|\nabla n_{\pm}\|_{L^3}\|\nabla u_{\pm}\|_{L^6}+\|n_{\pm}\|_{L^\infty}\|\nabla^{2}u_{\pm}\|_{L^2})\|\nabla n_{\pm}\|_{L^2}\nonumber\\
 &\lesssim\delta\|\nabla (n_{\pm},\nabla u_{\pm})\|_{L^2}^2.
\end{align*}
Arguing as in the estimate of $I_{11}$, we obtain
\begin{align*}
I_{21}=\int_{\mathbb{R}^3}\nabla^{\ell}(\nabla u_{\pm}\mathbb{E}_{\pm})\cdot \nabla^{\ell}\mathbb{E}_{\pm}\,dx\lesssim\delta\|\nabla^{\ell}(\mathbb{E}_{\pm}, \nabla u_{\pm})\|_{L^2}^2.
\end{align*}
Then, for the term $I_{12},$ integrating by parts and employing the commutator estimate (Lemma \ref{leA.7}), H\"{o}lder's, Sobolev's and Cauchy's inequalities, we obtain                                                                   \begin{align*}
I_{12}&=-\int_{\mathbb{R}^3}\nabla^{\ell}(u_{\pm}\cdot\nabla n_{\pm})\cdot\nabla^{\ell}n_{\pm}\,dx\nonumber\\
 & =-\int_{\mathbb{R}^3}(u_{\pm}\cdot\nabla\nabla^{\ell}n_{\pm}+[\nabla^{\ell},u_{\pm}]\cdot\nabla n_{\pm})\cdot\nabla^{\ell}n_{\pm}\,dx\nonumber\\
 &=-\int_{\mathbb{R}^3}u_{\pm}\cdot\nabla\frac{|\nabla^{\ell}n_{\pm}|^2}{2}\,dx-\int_{\mathbb{R}^3}[\nabla^{\ell},u_{\pm}]\cdot\nabla n_{\pm})\cdot\nabla^{\ell}n_{\pm}\,dx\nonumber\\
 &=\frac{1}{2}
 \int_{\mathbb{R}^3}\diver u_{\pm}|\nabla^{\ell}n_{\pm}|^2\,dx-\int_{\mathbb{R}^3}[\nabla^{\ell},u_{\pm}]\cdot\nabla n_{\pm})\cdot\nabla^{\ell}n_{\pm}\,dx\nonumber\\
 &\lesssim\|\nabla u_{\pm}\|_{L^\infty}\|\nabla^{\ell}n_{\pm}\|_{L^2}^2+(\|\nabla u_{\pm}\|_{L^{\infty}}\|\nabla^{\ell-1}\nabla n_{\pm}\|_{L^2}+\|\nabla^\ell u_{\pm}\|_{L^6}\|\nabla n_{\pm}\|_{L^3})\|\nabla^\ell n_{\pm}\|_{L^2}\nonumber\\
 &\lesssim\delta\|\nabla^{\ell}(n_{\pm}, \nabla u_{\pm})\|_{L^2}^2,
\end{align*}
for $2\leq\ell\leq N.$ For $\ell=1,$
\begin{align*}
I_{12}&=-\int_{\mathbb{R}^3}\nabla (u_{\pm}\cdot\nabla n_{\pm})\cdot\nabla n_{\pm}\,dx\nonumber\\
 &=\frac{1}{2}
 \int_{\mathbb{R}^3}\diver u_{\pm}|\nabla n_{\pm}|^2\,dx-\int_{\mathbb{R}^3}[\nabla ,u_{\pm}]\cdot\nabla n_{\pm})\cdot\nabla n_{\pm}\,dx\nonumber\\
 &\lesssim\|\nabla u_{\pm}\|_{L^6}\|\nabla n_{\pm}\|_{L^3}^2+(\|\nabla u_{\pm}\|_{L^{6}}\| \nabla n_{\pm}\|_{L^3}+\|\nabla u_{\pm}\|_{L^6}\|\nabla n_{\pm}\|_{L^3})\|\nabla  n_{\pm}\|_{L^2}\nonumber\\
 &\lesssim\delta\|\nabla (n_{\pm}, \nabla u_{\pm})\|_{L^2}^2.
\end{align*}
Hence, we have
\begin{align}\label{n3.22}
I_{1}=I_{11}+I_{12}\lesssim\delta\|\nabla^{\ell}(n_{\pm},\nabla u_{\pm})\|_{L^2}^2.
\end{align}
Using the same argument as for $I_{12}$, we obtain
 \begin{align*}
I_{22}=\int_{\mathbb{R}^3}\nabla^{\ell}(u_{\pm}\cdot\nabla \mathbb{E}_{\pm})\cdot \nabla^{\ell}\mathbb{E}_{\pm}\,dx\lesssim\delta\|\nabla^{\ell}(\mathbb{E}_{\pm}, \nabla u_{\pm})\|_{L^2}^2.
\end{align*}
Thus
\begin{align}\label{n3.23}
I_{2}=I_{21}+I_{22}\lesssim\delta\|\nabla^{\ell}(\mathbb{E}_{\pm},\nabla u_{\pm})\|_{L^2}^2.
\end{align}
For the term $I_{31}$, H\"{o}lder's inequality together with Lemmas \ref{leA.1}--\ref{leA.7} yields
\begin{align*}
 I_{31}&=\int_{\mathbb{R}^3}\nabla^{\ell}(\mathbb{E}^{jk}_{\pm}\nabla_{j}\mathbb{E}^{ik}_{\pm}-u_{\pm}\cdot\nabla u^{i}_{\pm}+f_{\pm}(n_{\pm})
 \nabla_{i}n_{\pm})\cdot\nabla^{\ell}u^i_{\pm}\,dx\nonumber\\
 &=-\int_{\mathbb{R}^3}\nabla^{\ell-1}(\mathbb{E}^{jk}_{\pm}\nabla_{j}\mathbb{E}^{ik}_{\pm}-u_{\pm}\cdot\nabla u^{i}_{\pm}+f_{\pm}(n_{\pm})
 \nabla_{i}n_{\pm})\cdot\nabla^{\ell+1}u^i_{\pm}\,dx\nonumber\\
 &\lesssim\|\nabla^{\ell-1}(\mathbb{E}^{jk}_{\pm}\nabla_{j}\mathbb{E}^{ik}_{\pm}-u_{\pm}\cdot\nabla u^{i}_{\pm}+f_{\pm}(n_{\pm})
 \nabla_{i}n_{\pm})\|_{L^2}\|\nabla^{\ell+1}u_{\pm}\|_{L^2}\nonumber\\
 &\lesssim(\|\nabla^{\ell-1}\mathbb{E}_{\pm}\|_{L^6}\|\nabla \mathbb{E}_{\pm}\|_{L^3}+\|\mathbb{E}_{\pm}\|_{L^\infty}\|\nabla^{\ell} \mathbb{E}_{\pm}\|_{L^2})\|\nabla^{\ell+1}u_{\pm}\|_{L^2}\nonumber\\
 &\quad+(\|\nabla^{\ell-1}u_{\pm}\|_{L^6}\|\nabla u_{\pm}\|_{L^3}+\|u_{\pm}\|_{L^\infty}\|\nabla^{\ell} u_{\pm}\|_{L^2})\|\nabla^{\ell+1}u_{\pm}\|_{L^2}\nonumber\\
 &\quad+(\|\nabla^{\ell-1}f_{\pm}(n_{\pm})\|_{L^6}\|\nabla n_{\pm}\|_{L^3}+\|f_{\pm}(n_{\pm})\|_{L^\infty}\|\nabla^{\ell} n_{\pm}\|_{L^2})\|\nabla^{\ell+1}u_{\pm}\|_{L^2}\nonumber\\
 &\lesssim(\|\nabla^{\ell}\mathbb{E}_{\pm}\|_{L^2}\|\nabla \mathbb{E}_{\pm}\|_{L^3}+\|\mathbb{E}_{\pm}\|_{L^\infty}\|\nabla^{\ell} \mathbb{E}_{\pm}\|_{L^2})\|\nabla^{\ell+1}u_{\pm}\|_{L^2}\nonumber\\
 &\quad+(\|\nabla^{\ell}u_{\pm}\|_{L^2}\|\nabla u_{\pm}\|_{L^3}+\|u_{\pm}\|_{L^\infty}\|\nabla^{\ell} u_{\pm}\|_{L^2})\|\nabla^{\ell+1}u_{\pm}\|_{L^2}\nonumber\\
 &\quad+(\|\nabla^{\ell}f_{\pm}(n_{\pm})\|_{L^2}\|\nabla n_{\pm}\|_{L^3}+\|f_{\pm}(n_{\pm})\|_{L^\infty}\|\nabla^{\ell} n_{\pm}\|_{L^2})\|\nabla^{\ell+1}u_{\pm}\|_{L^2}\nonumber\\
 &\lesssim\delta\|\nabla^{\ell}(n_{\pm},u_{\pm},\mathbb{E}_{\pm},\nabla u_{\pm})\|_{L^2}^2.
\end{align*}
We turn to the estimation of the term $I_{32}.$
 \begin{align*}
 I_{32}&=-\int_{\mathbb{R}^3}\nabla^{\ell}[\tfrac{n_{\pm}}{1+n_{\pm}}(\mu_{\pm}\Delta u^i_{\pm}+(\mu_{\pm}+\lambda_{\pm})\nabla_i\diver u_{\pm})]\cdot \nabla^{\ell}u^i_{\pm}\,dx\nonumber\\
 &=-\int_{\mathbb{R}^3}\nabla^{\ell}[\mu_{\pm}\diver(\tfrac{n_{\pm}}{1+n_{\pm}}\nabla u^i_{\pm})]\cdot\nabla^{\ell}u^i_{\pm}\,dx
 +\int_{\mathbb{R}^3}\nabla^{\ell}[\mu_{\pm}\nabla(\tfrac{n_{\pm}}{1+n_{\pm}})\nabla u^i_{\pm}]\cdot\nabla^{\ell}u^i_{\pm}\,dx\nonumber\\
 &\quad-\int_{\mathbb{R}^3}\nabla^{\ell}[(\mu_{\pm}+\lambda_{\pm})\nabla_{i}(\tfrac{n_{\pm}}{1+n_{\pm}}\diver u_{\pm})]\cdot\nabla^{\ell}u^i_{\pm}\,dx
 +\int_{\mathbb{R}^3}\nabla^{\ell}[(\mu_{\pm}+\lambda_{\pm})\nabla_{i}(\tfrac{n_{\pm}}{1+n_{\pm}})\diver u_{\pm}]\cdot\nabla^{\ell}u^i_{\pm}\,dx\nonumber\\
 &=\int_{\mathbb{R}^3}\nabla^{\ell}[\mu_{\pm}(\tfrac{n_{\pm}}{1+n_{\pm}}\nabla u^i_{\pm})]\cdot\nabla^{\ell+1}u^i_{\pm}\,dx
 -\int_{\mathbb{R}^3}\nabla^{\ell-1}[\mu_{\pm}\nabla(\tfrac{n_{\pm}}{1+n_{\pm}})\nabla u^i_{\pm}]\cdot\Delta\nabla^{\ell-1}u^i_{\pm}\,dx\nonumber\\
 &\quad+\int_{\mathbb{R}^3}\nabla^{\ell}[(\mu_{\pm}+\lambda_{\pm})(\tfrac{n_{\pm}}{1+n_{\pm}}\diver u_{\pm})]\cdot\nabla^{\ell}\nabla_{i}u^i_{\pm}\,dx
 -\int_{\mathbb{R}^3}\nabla^{\ell-1}[(\mu_{\pm}+\lambda_{\pm})\nabla_{i}(\tfrac{n_{\pm}}{1+n_{\pm}})\diver u_{\pm}]\cdot\Delta\nabla^{\ell-1}u^i_{\pm}\,dx\nonumber\\
 &\lesssim\|\nabla^{\ell}(\tfrac{n_{\pm}}{1+n_{\pm}}\nabla u^i_{\pm})\|_{L^2}\|\nabla^{\ell+1}u_{\pm}\|_{L^2}+\|\nabla^{\ell-1}[\nabla(\tfrac{n_{\pm}}{1+n_{\pm}})\nabla u^i_{\pm}]\|_{L^{2}}\|\nabla^{\ell+1}u_{\pm}\|_{L^2}\nonumber\\
 &\quad +\|\nabla^{\ell}(\tfrac{n_{\pm}}{1+n_{\pm}}\diver u_{\pm})\|_{L^2}\|\nabla^{\ell+1}u_{\pm}\|_{L^2}+\|\nabla^{\ell-1}[\nabla_{i}(\tfrac{n_{\pm}}{1+n_{\pm}})\diver u_{\pm}]\|_{L^{2}}\|\nabla^{\ell+1}u_{\pm}\|_{L^2}\nonumber\\
 &\lesssim(\|n_{\pm}\|_{L^\infty}\|\nabla^{\ell+1}u_{\pm}\|_{L^2}+\|\nabla^{\ell}n_{\pm}\|_{L^2}\|\nabla u_{\pm}\|_{L^\infty})\|\nabla^{\ell+1}u_{\pm}\|_{L^2}\nonumber\\
 &\quad+(\|\nabla^{\ell}n_{\pm}\|_{L^2}\|\nabla u_{\pm}\|_{L^\infty}+\|\nabla n_{\pm}\|_{L^3}\|\nabla^{\ell} u_{\pm}\|_{L^6})\|\nabla^{\ell+1}u_{\pm}\|_{L^2}\nonumber\\
 &\lesssim\delta\|\nabla^{\ell} (n_{\pm},\nabla u_{\pm})\|_{L^2}^2,
\end{align*}
for $2\leq\ell\leq N.$ For $\ell=1,$
 \begin{align*}
 I_{32}
 &=\int_{\mathbb{R}^3}\nabla[\mu_{\pm}(\tfrac{n_{\pm}}{1+n_{\pm}}\nabla u^i_{\pm})]\cdot\nabla^{2}u^i_{\pm}\,dx
 -\int_{\mathbb{R}^3}[\mu_{\pm}\nabla(\tfrac{n_{\pm}}{1+n_{\pm}})\nabla u^i_{\pm}]\cdot\Delta u^i_{\pm}\,dx\nonumber\\
 &\quad+\int_{\mathbb{R}^3}\nabla[(\mu_{\pm}+\lambda_{\pm})(\tfrac{n_{\pm}}{1+n_{\pm}}\diver u_{\pm})]\cdot\nabla\nabla_{i}u^i_{\pm}\,dx
 -\int_{\mathbb{R}^3}[(\mu_{\pm}+\lambda_{\pm})\nabla_{i}(\tfrac{n_{\pm}}{1+n_{\pm}})\diver u_{\pm}]\cdot\Delta u^i_{\pm}\,dx\nonumber\\
 &\lesssim(\|n_{\pm}\|_{L^\infty}\|\nabla^{2}u_{\pm}\|_{L^2}+\|\nabla n_{\pm}\|_{L^3}\|\nabla  u_{\pm}\|_{L^6})\|\nabla^{2}u_{\pm}\|_{L^2}\nonumber\\
 &\lesssim\delta\|\nabla  (n_{\pm},\nabla u_{\pm})\|_{L^2}^2.
\end{align*}
Hence
\begin{align}\label{dn3.24}
I_{3}=I_{31}+I_{32}\lesssim\delta\|\nabla^{\ell}(n_{\pm},u_{\pm},\mathbb{E}_{\pm},\nabla u_{\pm})\|_{L^2}^2.
\end{align}
Besides, instead of the estimate in \eqref{3.21}, we obtain
\begin{align}\label{d3.21}
&\int_{\mathbb{R}^3}\nabla^{\ell}(n_{-}u_{-})\cdot\nabla^{\ell}\nabla\phi -\nabla^{\ell}(n_{+}u_{+})\cdot\nabla^{\ell}\nabla\phi \,dx\nonumber\\
&\lesssim\|\nabla^{\ell}\nabla\phi\|_{L^6}(\|\nabla^{\ell}n_{\pm}\|_{L^2}\| u_{\pm}\|_{L^{3}}
+\|\nabla^{\ell}u_{\pm}\|_{L^6}\|n_{\pm}\|_{L^{3/2}})\nonumber\\
&\lesssim\delta\|\nabla^{\ell}(\nabla^2\phi,n_{\pm},\nabla u_{\pm})\|_{L^2}^2.
\end{align}
Combining \eqref{3.21} of Lemma \ref{le3.1} and \eqref{d3.21}, we get
\begin{align}\label{3.49}
-\int_{\mathbb{R}^3}\nabla^{\ell}(\nabla_{i}\phi)\cdot \nabla^{\ell}u^{i}\,dx\ge\tfrac{1}{2}\frac{d}{dt}\int_{\mathbb{R}^3}|\nabla^{\ell}\nabla\phi|^{2}\,dx
-C\delta\|\nabla^{\ell}(\nabla^2\phi,n_{\pm},\nabla u_{\pm})\|_{L^{2}}^{2}.
\end{align}
Therefore, \eqref{d3.26}--\eqref{3.49}, together with $\|\nabla^{\ell}(\nabla^2\phi)\|_{L^{2}}^{2}\lesssim\|\nabla^{\ell}n_{\pm}\|_{L^{2}}^{2},$ imply
\eqref{3.25}. This completes the proof of Lemma \ref{le3.2}.
\end{proof}

Thirdly, we derive the dissipation estimates for $n_{\pm}.$
\begin{Lemma}\label{le3.3}
Suppose that
\begin{align*}
\|(n_{\pm},u_{\pm},\mathbb{E}_{\pm})\|_{H^2}+\|\nabla\phi\|_{L^2}\leq\delta\ll1 \quad\text{for} \quad N=2,
\end{align*}
or
\begin{align*}
\|(n_{\pm},u_{\pm},\mathbb{E}_{\pm})\|_{H^3}+\|\nabla\phi\|_{L^2}\leq\delta\ll1 \quad\text{for} \quad N\geq3.
\end{align*}
Then, for $0\leq \ell\leq N-1$, one
has
\begin{align}\label{3.50}
\frac{d}{dt}\int_{\mathbb{R}^{3}}\nabla^{\ell}u_{\pm}\cdot\nabla^{\ell+1}n_{\pm}\,dx+C\|\nabla^{\ell+1}n_{\pm}\|_{L^2}^{2}
+C\|\nabla^{\ell}\Delta\phi\|_{L^2}^{2}\lesssim \|\nabla^{\ell+1}(u_{\pm},\nabla u_{\pm})\|_{L^{2}}^{2}+\delta\|\nabla^{\ell+1}\mathbb{E}_{\pm}\|_{L^2}^{2}.
\end{align}
\end{Lemma}
\begin{proof}
By identity \eqref{id-1}, it follows that for all $t\ge0$,
\begin{align*}
\diver \diver [(1+n_{\pm})(\mathbb{E}_{\pm}+\mathbb{I})^{\top}]=0,
\end{align*}
which yields
\begin{align}\label{id-4}
\diver \diver (\mathbb{E}_{\pm}^{\top})=-\Delta n_{\pm}-\diver \diver (n_{\pm}\mathbb{E}_{\pm}).
\end{align}
Applying $\nabla_{i}$ to each of $\eqref{2.1}_{2}$ and $\eqref{2.1}_{5}$ and summing over $i$ in each equation, by \eqref{id-4}, we have
\begin{align}\label{3.51}
&(\diver u_{-})_{t}-(2\mu_{-}+\lambda_{-})\Delta \diver u_{-}+2\Delta n_{-}-\Delta\phi\nonumber\\
&=\nabla_{i}\left[\mathbb{E}^{jk}_{-}\nabla_{j}\mathbb{E}^{ik}_{-}-u_{-}\cdot\nabla u^{i}_{-}+f_{-}(n_{-})\nabla_{i}n_{-}-\tfrac{n_{-}}{1+n_{-}}(\mu\Delta u^{i}_{-}+(\mu+\lambda)\nabla_{i}\diver u_{-})\right]\nonumber\\
&\quad -\diver \diver (n_{-}\mathbb{E}_{-}),
\end{align}
and
\begin{align}\label{d3.51}
&(\diver u_{+})_{t}-(2\mu_{+}+\lambda_{+})\Delta \diver u_{+}+2\Delta n_{+}+\Delta\phi\nonumber\\
&=\nabla_{i}\left[\mathbb{E}^{jk}_{+}\nabla_{j}\mathbb{E}^{ik}_{+}-u_{+}\cdot\nabla u^{i}_{+}+f_{+}(n_{+})\nabla_{i}n_{+}\right]\nonumber\\&\quad-\nabla_{i}\left[\tfrac{n_{+}}{1+n_{+}}(\mu\Delta u^{i}_{+}+(\mu+\lambda)\nabla_{i}\diver u_{+})\right]-\diver \diver (n_{+}\mathbb{E}_{+}).
\end{align}
Let $0\leq \ell\leq N-1$. Applying $\nabla^{\ell}$ to Eq. \eqref{3.51}, \eqref{d3.51} and taking the $L^2$ inner product of the resulting identity with $\nabla^{\ell}n_{-}$,$\nabla^{\ell}n_{+}$, respectively, by summing them up, we have
\begin{align}\label{3.52}
2&\|\nabla^{\ell+1}n_{\pm}\|_{L^{2}}^{2}+\|\nabla^{\ell}\Delta\phi\|_{L^{2}}^{2}\nonumber\\
&=\int_{\mathbb{R}^{3}}(\nabla^{\ell}\diver u_{\pm})_{t}\cdot\nabla^{\ell}n_{\pm}-(2\mu_{\pm}+\lambda_{\pm})\nabla^{\ell}\Delta \diver u_{\pm}\cdot\nabla^{\ell}n_{\pm}+\nabla^{\ell}\diver \diver (n_{\pm}\mathbb{E}_{\pm})\cdot\nabla^{\ell}n_{\pm}\,dx\nonumber\\
&\quad-\int_{\mathbb{R}^{3}}\nabla^{\ell}\nabla_{i}
\left[\mathbb{E}^{jk}_{\pm}\nabla_{j}\mathbb{E}^{ik}_{\pm}-u_{\pm}\cdot\nabla u^{i}_{\pm}+f_{\pm}(n_{\pm})\nabla_{i}n_{\pm}\right]\cdot\nabla^{\ell}n_{\pm}\,dx\nonumber\\
&\quad+\int_{\mathbb{R}^{3}}\nabla^{\ell}\nabla_{i}
\left[\tfrac{n_{\pm}}{1+n_{\pm}}(\mu_{\pm}\Delta u^{i}_{\pm}+(\mu_{\pm}+\lambda_{\pm})\nabla_{i}\diver u_{\pm})\right]\cdot\nabla^{\ell}n_{\pm}\,dx\nonumber\\
&=\frac{d}{dt}\int_{\mathbb{R}^{3}}\nabla^{\ell}\diver u_{\pm}\cdot\nabla^{\ell}n_{\pm}\,dx+\int_{\mathbb{R}^{3}}\nabla^{\ell}\diver u_{\pm}\cdot\nabla^{\ell}\diver [(n_{\pm}+1)u_{\pm}]\,dx\nonumber\\
&\quad-\int_{\mathbb{R}^{3}}(2\mu_{\pm}+\lambda_{\pm})\nabla^{\ell}\Delta \diver u_{\pm}\cdot\nabla^{\ell}n_{\pm}\,dx\nonumber\\
&\quad+\int_{\mathbb{R}^{3}}\nabla^{\ell}\diver \diver (n_{\pm}\mathbb{E}_{\pm})\cdot\nabla^{\ell}n_{\pm}\,dx\nonumber\\
&\quad-\int_{\mathbb{R}^{3}}\nabla^{\ell}\nabla_{i}
\left[\mathbb{E}^{jk}_{\pm}\nabla_{j}\mathbb{E}^{ik}_{\pm}-u_{\pm}\cdot\nabla u^{i}_{\pm}+f_{\pm}(n_{\pm})\nabla_{i}n_{\pm}\right]\cdot\nabla^{\ell}n_{\pm}\,dx\nonumber\\
&\quad+\int_{\mathbb{R}^{3}}\nabla^{\ell}\nabla_{i}
\left[\tfrac{n_{\pm}}{1+n_{\pm}}(\mu_{\pm}\Delta u^{i}_{\pm}+(\mu_{\pm}+\lambda_{\pm})\nabla_{i}\diver u_{\pm})\right]\cdot\nabla^{\ell}n_{\pm}\,dx\nonumber\\&:=Q_{1}+Q_{2}+Q_{3}+Q_4+Q_5.
\end{align}
For the term $Q_{11},$ integrating by parts gives
\begin{align*}
Q_{11}=\frac{d}{dt}\int_{\mathbb{R}^{3}}\nabla^{\ell}\diver u_{\pm}\cdot\nabla^{\ell}n_{\pm}\,dx=-\frac{d}{dt}\int_{\mathbb{R}^{3}}\nabla^{\ell}u_{\pm}\cdot\nabla^{\ell+1}n_{\pm}\,dx.
\end{align*}
For the term $Q_{12},$ using H\"{o}lder's inequality, Lemma \ref{leA.1} and Lemma \ref{leA.7}, we get
\begin{align*}
Q_{12}&=\int_{\mathbb{R}^{3}}\nabla^{\ell}\diver u_{\pm}\cdot\nabla^{\ell}\diver [(n_{\pm}+1)u_{\pm}]\,dx=\|\nabla^{\ell}\diver u_{\pm}\|_{L^2}^2+\int_{\mathbb{R}^{3}}\nabla^{\ell}\diver u_{\pm}\cdot\nabla^{\ell}\diver (n_{\pm}u_{\pm})\,dx\nonumber\\&\lesssim\|\nabla^{\ell}\diver u_{\pm}\|_{L^2}^2+\|\nabla^{\ell+1} u_{\pm}\|_{L^2}^2(\|\nabla^{\ell+1}n_{\pm}\|_{L^2}\|u_{\pm}\|_{L^\infty}+\|\nabla^{\ell+1}u_{\pm}\|_{L^2}\|n_{\pm}\|_{L^\infty})\nonumber\\&\lesssim\|\nabla^{\ell+1} u_{\pm}\|_{L^2}^2+\delta\|\nabla^{\ell+1} (n_{\pm},u_{\pm})\|_{L^2}^2.
\end{align*}
Combining the estimates for $Q_{11}$ and $Q_{12}$, we obtain                                                                                                                                                                                                                                         \begin{align}\label{3.58}
&Q_1=Q_{11}+Q_{12}\lesssim-\frac{d}{dt}\int_{\mathbb{R}^{3}}\nabla^{\ell}u_{\pm}\cdot\nabla^{\ell+1}n_{\pm}\,dx+\|\nabla^{\ell+1} u_{\pm}\|_{L^2}^2+\delta\|\nabla^{\ell+1} (n_{\pm},u_{\pm})\|_{L^2}^2.
\end{align}
Next, for the term $Q_2,$ in view of integration by parts, H\"{o}lder's inequality and Lemma \ref{leA.1}, we obtain                                                                                                                 \begin{align}\label{3.59}
Q_{2}&=-\int_{\mathbb{R}^{3}}(2\mu_{\pm}+\lambda_{\pm})\nabla^{\ell}\Delta \diver u_{\pm}\cdot\nabla^{\ell}n_{\pm}\,dx\nonumber\\
&=\int_{\mathbb{R}^{3}}(2\mu_{\pm}+\lambda_{\pm})\nabla^{\ell}\Delta u_{\pm}\cdot\nabla^{\ell+1}n_{\pm}\,dx\nonumber\\
&\lesssim\|\nabla^{\ell+2}u_{\pm}\|_{L^2}\|\nabla^{\ell+1}n_{\pm}\|_{L^2}\nonumber\\
&\lesssim\|\nabla^{\ell+1}\nabla u_{\pm})\|_{L^2}^2+\delta\|\nabla^{\ell+1}n_{\pm}\|_{L^2}^2.
\end{align}
Estimating $Q_3$ in the same way as $Q_{2}$, we obtain
\begin{align}\label{3.60}
Q_3&=\int_{\mathbb{R}^{3}}\nabla^{\ell}\diver \diver (n_{\pm}\mathbb{E}_{\pm})\cdot\nabla^{\ell}n_{\pm}\,dx=-\int_{\mathbb{R}^{3}}\nabla^{\ell}\diver (n_{\pm}\mathbb{E}_{\pm})\cdot\nabla^{\ell+1}n_{\pm}\,dx\nonumber\\
&\lesssim\|\nabla^{\ell}\diver (n_{\pm}\mathbb{E}_{\pm})\|_{L^2}\|\nabla^{\ell+1}n_{\pm}\|_{L^2}\nonumber\\
&\lesssim(\|\nabla^{\ell+1}n_{\pm}\|_{L^2}\|\mathbb{E}_{\pm}\|_{L^\infty}+\|\nabla^{\ell+1}\mathbb{E}_{\pm}\|_{L^2}\|n_{\pm}\|_{L^\infty})\|\nabla^{\ell+1}n_{\pm}\|_{L^2}\nonumber\\
&\lesssim\delta\|\nabla^{\ell+1}(n_{\pm},\mathbb{E}_{\pm})\|_{L^2}^2.
\end{align}
Similarly, using integration by parts together with H\"{o}lder's inequality and Lemmas \ref{leA.1}--\ref{leA.7} yields
\begin{align}\label{3.61}
Q_4&=-\int_{\mathbb{R}^{3}}\nabla^{\ell}\nabla_{i}\left[\mathbb{E}^{jk}_{\pm}\nabla_{j}\mathbb{E}^{ik}_{\pm}-u_{\pm}\cdot\nabla u^{i}_{\pm}+f_{\pm}(n_{\pm})\nabla_{i}n_{\pm}\right]\cdot\nabla^{\ell}n_{\pm}\,dx\nonumber\\
&=\int_{\mathbb{R}^{3}}\nabla^{\ell}\left[\mathbb{E}^{jk}_{\pm}\nabla_{j}\mathbb{E}^{ik}_{\pm}-u_{\pm}\cdot\nabla u^{i}_{\pm}+f_{\pm}(n_{\pm})\nabla_{i}n_{\pm}\right]\cdot\nabla^{\ell+1}n_{\pm}\,dx\nonumber\\
&\lesssim\|\nabla^{\ell}\left[\mathbb{E}^{jk}_{\pm}\nabla_{j}\mathbb{E}^{ik}_{\pm}-u_{\pm}\cdot\nabla u^{i}_{\pm}+f_{\pm}(n_{\pm})\nabla_{i}n_{\pm}\right]\|_{L^2}\|\nabla^{\ell+1}n_{\pm}\|_{L^2}\nonumber\\
&\lesssim(\|\nabla^{\ell}\mathbb{E}_{\pm}\|_{L^6}\|\nabla \mathbb{E}_{\pm}\|_{L^3}+\|\mathbb{E}_{\pm}\|_{L^\infty}\|\nabla^{\ell+1} \mathbb{E}_{\pm}\|_{L^2})\|\nabla^{\ell+1}n_{\pm}\|_{L^2}\nonumber\\
&\quad+(\|\nabla^{\ell}u_{\pm}\|_{L^6}\|\nabla u_{\pm}\|_{L^3}+\|u_{\pm}\|_{L^\infty}\|\nabla^{\ell+1} u_{\pm}\|_{L^2})\|\nabla^{\ell+1}n_{\pm}\|_{L^2}\nonumber\\
&\quad+(\|\nabla^{\ell}n_{\pm}\|_{L^6}\|\nabla n_{\pm}\|_{L^3}+\|n_{\pm}\|_{L^\infty}\|\nabla^{\ell+1} n_{\pm}\|_{L^2})\|\nabla^{\ell+1}n_{\pm}\|_{L^2}\nonumber\\
&\lesssim\delta\|\nabla^{\ell+1}(n_{\pm},u_{\pm},\mathbb{E}_{\pm},\nabla u_{\pm})\|_{L^2}^2.
\end{align}
For the term $Q_5$, we have
\begin{align}\label{nnn3.61}
Q_5&=
\int_{\mathbb{R}^{3}}\nabla^{\ell}\nabla_{i}
\left[\tfrac{n_{\pm}}{1+n_{\pm}}(\mu_{\pm}\Delta u^{i}_{\pm}+(\mu_{\pm}+\lambda_{\pm})\nabla_{i}\diver u_{\pm})\right]\cdot\nabla^{\ell}n_{\pm}\,dx\nonumber\\
&\lesssim(\|\nabla^{\ell}n_{\pm}\|_{L^6}\|\nabla^2 u_{\pm}\|_{L^3}+\|n_{\pm}\|_{L^\infty}\|\nabla^{\ell+2} u_{\pm}\|_{L^2})\|\nabla^{\ell+1}n_{\pm}\|_{L^2}\nonumber\\
&\lesssim\delta\|\nabla^{\ell+1}(n_{\pm},u_{\pm},\nabla u_{\pm})\|_{L^2}^2,
\end{align}
for $1\leq \ell\leq N-1$. For $\ell=0,$
\begin{align}\label{nnnn3.61}
Q_5&=
\int_{\mathbb{R}^{3}} \nabla_{i}
\left[\tfrac{n_{\pm}}{1+n_{\pm}}(\mu_{\pm}\Delta u^{i}_{\pm}+(\mu_{\pm}+\lambda_{\pm})\nabla_{i}\diver u_{\pm})\right]\cdot n_{\pm}\,dx\nonumber\\
&\lesssim \|n_{\pm}\|_{L^\infty}\|\nabla^{ 2} u_{\pm}\|_{L^2} \|\nabla n_{\pm}\|_{L^2}\nonumber\\
&\lesssim\delta\|\nabla (n_{\pm},\nabla u_{\pm})\|_{L^2}^2.
\end{align}
Inserting the estimates \eqref{3.58}--\eqref{nnnn3.61} into \eqref{3.52} yields \eqref{3.50} for $0\leq \ell\leq N-1$.
\end{proof}

Fourthly, we derive the dissipation estimates for $\mathbb{E}^{\top}_{\pm}-\mathbb{E}_{\pm}.$

\begin{Lemma}\label{le3.4}
Suppose
\begin{align*}
\|(n_{\pm},u_{\pm},\mathbb{E}_{\pm})\|_{H^2}+\|\nabla\phi\|_{L^2}\leq\delta\ll1 \quad\text{for} \quad N=2,
\end{align*}
or
\begin{align*}
\|(n_{\pm},u_{\pm},\mathbb{E}_{\pm})\|_{H^3}+\|\nabla\phi\|_{L^2}\leq\delta\ll1 \quad\text{for} \quad N\geq3.
\end{align*}
Then, for $0\leq \ell\leq N-1$, there
holds
\begin{align}\label{3.66}
\frac{d}{dt}&\int_{\mathbb{R}^{3}}\nabla^{\ell}(\nabla u_{\pm}-(\nabla u_{\pm})^{\top})\cdot \nabla^{\ell}(\mathbb{E}_{\pm}-\mathbb{E}^{\top}_{\pm})\,dx+C\|\nabla^{\ell+1}(\mathbb{E}^{\top}_{\pm}-\mathbb{E}_{\pm})\|_{L^{2}}^{2}\nonumber\\&\lesssim\|\nabla^{\ell+1}(u_{\pm},\nabla u_{\pm})\|_{L^2}^{2}+\delta\|\nabla^{\ell+1}(n_{\pm},\mathbb{E}_{\pm})\|_{L^{2}}^{2}.
\end{align}
\end{Lemma}
\begin{proof}
Since \eqref{id-2} holds and $\mathbb{E}_{\pm}=\mathbb{F}_{\pm}-\mathbb{I}$, it follows that
$$\nabla_{k}\mathbb{E}^{ij}_{\pm}+\mathbb{E}^{lk}_{\pm}\nabla_{l}\mathbb{E}^{ij}_{\pm}=\nabla_{j}\mathbb{E}^{ik}_{\pm}+\mathbb{E}^{lj}_{\pm}\nabla_{l}\mathbb{E}^{ik}_{\pm}, \quad \forall\ t\geq0.$$
Consequently,  it is easy to see that
 \begin{align}\label{3.67''}
\nabla_j\nabla_k\mathbb{E}^{ik}_{\pm}-\nabla_i\nabla_k\mathbb{E}^{jk}_{\pm}
&=\nabla_k\nabla_j\mathbb{E}^{ik}_{\pm}-\nabla_k\nabla_i\mathbb{E}^{jk}_{\pm}\nonumber\\
&=\nabla_k\nabla_k\mathbb{E}^{ij}_{\pm}-\nabla_k\nabla_k\mathbb{E}^{ji}_{\pm}+\mathbb{R}_{\pm}^{ij}
=\Delta(\mathbb{E}^{ij}_{\pm}-\mathbb{E}^{ji}_{\pm})+\mathbb{R}_{\pm}^{ij} ,\quad i,j=1,2,3,
\end{align}
with
\begin{align*}
\mathbb{R}^{ij}_{\pm}:=\nabla_k(\mathbb{E}^{lk_{\pm}}\nabla_l\mathbb{E}^{ij}_{\pm}-\mathbb{E}^{lj}_{\pm}\nabla_l\mathbb{E}^{ik}_{\pm})
-\nabla_k(\mathbb{E}^{lk}_{\pm}\nabla_l\mathbb{E}^{ji}_{\pm}-\mathbb{E}^{li}_{\pm}\nabla_l\mathbb{E}^{jk}_{\pm}).
\end{align*}
In matrix form, \eqref{3.67''} reads
\begin{align}\label{3.67}
\cur\diver\mathbb{E}=\Delta(\mathbb{E}-\mathbb{E}^\top)+\mathbb{R},
\end{align}
where $\cur\diver\mathbb{E}=(\nabla_j\nabla_k\mathbb{E}^{ik}-\nabla_i\nabla_k\mathbb{E}^{jk})$, $\mathbb{E}-\mathbb{E}^\top=(\mathbb{E}^{ij}-\mathbb{E}^{ji})$, and $\mathbb{R}=(\mathbb{R}^{ij})$.
Taking the difference $\eqref{2.1}_{3}^{\top}-\eqref{2.1}_{3}$, $\eqref{2.1}_{6}^{\top}-\eqref{2.1}_{6}$ yields
\begin{align}\label{3.68}
(\mathbb{E}^{\top}_{-}-\mathbb{E}_{-})_{t}+\nabla u_{-}-(\nabla u_{-})^{\top}=(\nabla u_{-}\mathbb{E}_{-})^{\top}-\nabla u_{-}\mathbb{E}_{-}-u_{-}\cdot\nabla(\mathbb{E}_{-}^{\top}-\mathbb{E}_{-}),
\end{align}
and
\begin{align}\label{d3.68}
(\mathbb{E}^{\top}_{+}-\mathbb{E}_{+})_{t}+\nabla u_{+}-(\nabla u_{+})^{\top}=(\nabla u_{+}\mathbb{E}_{+})^{\top}-\nabla u_{+}\mathbb{E}_{+}-u_{+}\cdot\nabla(\mathbb{E}_{+}^{\top}-\mathbb{E}_{+}).
\end{align}
Applying $\nabla$ to Eqs. $\eqref{2.1}_{2}$ and using \eqref{3.67}  implies that                                                                                                                                   \begin{align}\label{3.69}
(\nabla u_{-}-(\nabla u_{-})^{\top})_{t}-\mu_{-}\Delta(\nabla u_{-}-(\nabla u_{-})^{\top})+\Delta(\mathbb{E}^{\top}_{-}-\mathbb{E}_{-})=\nabla G_{-}-(\nabla G_{-})^{\top}+\mathbb{R}_{-},
\end{align}
and
\begin{align}\label{d3.69}
(\nabla u_{+}-(\nabla u_{+})^{\top})_{t}-\mu_{+}\Delta(\nabla u_{+}-(\nabla u_{+})^{\top})+\Delta(\mathbb{E}^{\top}_{+}-\mathbb{E}_{+})=\nabla G_{+}-(\nabla G_{+})^{\top}+\mathbb{R}_{+},
\end{align}
where
\begin{align*}
&G_{\pm}:=(G^1_{\pm},G^2_{\pm},G^3_{\pm})^{\top},\nonumber\\
&G^i_{\pm}:=\mathbb{E}^{lk}_{\pm}\nabla_l\mathbb{E}^{ik}_{\pm}-u_{\pm}\cdot \nabla u^i_{\pm}+f_{\pm}(n_{\pm})\nabla_{i}n_{\pm}-\tfrac{n_{\pm}}{1+n_{\pm}}(\mu_{\pm}\Delta u^i_{\pm}+(\mu_{\pm}+\lambda_{\pm})\nabla_i\diver  u_{\pm}),\ i=1,2,3.
\end{align*}
It is easy to see that
\begin{align*}
&\nabla\nabla n_{\pm}=(\nabla\nabla n_{\pm})^{\top},\nonumber\\
&\nabla\nabla \diver  u_{\pm}=(\nabla\nabla \diver  u_{\pm})^{\top},\quad \nabla\nabla\phi=(\nabla\nabla\phi)^{\top}.
\end{align*}
Thus, the terms involving $\nabla\nabla n_{\pm},\nabla\nabla \diver  u_{\pm},\nabla\nabla\phi$ vanish.
Let $0\leq \ell\leq N-1$. Applying $\nabla^{\ell}$ to Eq. \eqref{3.69}, \eqref{d3.69}, taking the $L^2$ inner product of the resulting identity with $\nabla^{\ell}(\mathbb{E}^{\top}_{-}-\mathbb{E}_{-})$, $\nabla^{\ell}(\mathbb{E}^{\top}_{+}-\mathbb{E}_{+})$, respectively, and summing them up, we obtain
\begin{align}\label{3.70}
&-\frac{d}{dt}\int_{\mathbb{R}^3}\nabla^{\ell}(\nabla u_{\pm}-(\nabla u_{\pm})^{\top})\cdot\nabla^\ell(\mathbb{E}^{\top}_{\pm}-\mathbb{E}_{\pm})\,dx+\|\nabla^{\ell+1}(\mathbb{E}^{\top}_{\pm}-\mathbb{E}_{\pm})\|_{L^2}^2\nonumber\\
&=-\int_{\mathbb{R}^3}\nabla^{\ell}(\nabla u_{\pm}-(\nabla u_{\pm})^{\top})\cdot\nabla^\ell(\mathbb{E}^{\top}_{\pm}-\mathbb{E}_{\pm})_{t}\,dx\nonumber\\
&\quad-\mu_{\pm}\int_{\mathbb{R}^3}\nabla^{\ell}\Delta(\nabla u_{\pm}-(\nabla u_{\pm})^{\top})\cdot\nabla^\ell(\mathbb{E}^{\top}_{\pm}-\mathbb{E}_{\pm})\,dx\nonumber\\
&\quad-\int_{\mathbb{R}^3}\nabla^{\ell}[(\nabla G_{\pm})-(\nabla G_{\pm})^{\top}]\cdot\nabla^{\ell}(\mathbb{E}^{\top}_{\pm}-\mathbb{E}_{\pm})\,dx\nonumber\\
&\quad-\int_{\mathbb{R}^3}\nabla^{\ell}\mathbb{R}_{\pm}\cdot\nabla^{\ell}(\mathbb{E}^{\top}_{\pm}-\mathbb{E}_{\pm})\,dx\nonumber\\
&:=L_1+L_2+L_3+L_4.
\end{align}
Note that the system \eqref{3.68}--\eqref{d3.69} is similar to the system  $\eqref{2.1}_{1}$, $\eqref{2.1}_{4}$ and \eqref{3.51}--\eqref{d3.51}.
For the term $L_{1},$ \eqref{3.68}, H\"{o}lder's inequality, Lemma \ref{leA.1} and Lemma \ref{leA.7} imply                                                                                               \begin{align}\label{3.72}
L_{1}&=-\int_{\mathbb{R}^3}\nabla^{\ell}(\nabla u_{\pm}-(\nabla u_{\pm})^{\top})\cdot\nabla^\ell(\mathbb{E}^{\top}_{\pm}-\mathbb{E}_{\pm})_{t}\,dx\nonumber\\&=-\int_{\mathbb{R}^3}\nabla^{\ell}(\nabla u_{\pm}-(\nabla u_{\pm})^{\top})\nonumber\\&
\quad\quad\quad\cdot\nabla^\ell[(\nabla u_{\pm}\mathbb{E}_{\pm})^{\top}-\nabla u_{\pm}\mathbb{E}_{\pm}-u_{\pm}\cdot\nabla(\mathbb{E}^{\top}_{\pm}-\mathbb{E}_{\pm})-(\nabla u_{\pm}-(\nabla u_{\pm})^{\top})]\,dx\nonumber\\&\lesssim\|\nabla^{\ell}(\nabla u_{\pm}-(\nabla u_{\pm})^{\top})\|_{L^2}^2\nonumber\\
&\quad+\|\nabla^{\ell+1}u_{\pm}\|_{L^2}(\|\nabla^{\ell+1}u_{\pm}\|_{L^2}\|\mathbb{E}_{\pm}\|_{L^\infty}+\|\nabla u_{\pm}\|_{L^3}\|\nabla^{\ell}\mathbb{E}_{\pm}\|_{L^6}\nonumber\\
&\quad\quad+\|\nabla \mathbb{E}_{\pm}\|_{L^3}\|\nabla^{\ell}u_{\pm}\|_{L^6}+\|\nabla^{\ell+1}\mathbb{E}_{\pm}\|_{L^2}\|u_{\pm}\|_{L^\infty})\nonumber\\
&\lesssim\|\nabla^{\ell+1}u_{\pm}\|_{L^2}^2+\delta\|\nabla^{\ell+1}\mathbb{E}_{\pm}\|_{L^2}^2.
\end{align}
For the term $L_2,$ integration by parts and H\"{o}lder's inequality yield                                                                                                                                  \begin{align}\label{3.80}
L_2&=-\mu_{\pm}\int_{\mathbb{R}^3}\nabla^{\ell}\Delta(\nabla u_{\pm}-(\nabla u_{\pm})^{\top})\cdot\nabla^\ell(\mathbb{E}^{\top}_{\pm}-\mathbb{E}_{\pm})\,dx\nonumber\\
&=\mu_{\pm}\int_{\mathbb{R}^3}\nabla^{\ell+1}\Delta(\nabla u_{\pm}-(\nabla u_{\pm})^{\top})\cdot\nabla^{\ell+1}(\mathbb{E}^{\top}_{\pm}-\mathbb{E}_{\pm})\,dx\nonumber\\
&\lesssim\|\nabla^{\ell+2}u_{\pm}\|_{L^2}\|\nabla^{\ell+1}(\mathbb{E}^{\top}_{\pm}-\mathbb{E}_{\pm})\|_{L^2}
\lesssim\|\nabla^{\ell+2}u_{\pm}\|_{L^2}^2+\delta\|\nabla^{\ell+1}(\mathbb{E}^{\top}_{\pm}-\mathbb{E}_{\pm})\|_{L^2}^2.
\end{align}
For the term $L_3$, applying integration by parts, H\"{o}lder's inequality and Lemmas \ref{leA.1}--\ref{leA.7} gives
\begin{align}
L_{3}&=-\int_{\mathbb{R}^3}\nabla^{\ell}\nabla_j[\mathbb{E}^{lk}_{\pm}\nabla_l\mathbb{E}^{ik}_{\pm}
-u_{\pm}\cdot \nabla u^i_{\pm}+f_{\pm}(n_{\pm})\nabla_{i}n_{\pm}]\cdot\nabla^{\ell}(\mathbb{E}^{ji}_{\pm}-\mathbb{E}^{ij}_{\pm})\,dx\nonumber\\
&\quad+\int_{\mathbb{R}^3}\nabla^{\ell}{\nabla_j[\tfrac{n_{\pm}}{1+n_{\pm}}(\mu_{\pm}\Delta u^i_{\pm}+(\mu_{\pm}+\lambda_{\pm})\nabla_i\diver  u_{\pm})]}\cdot\nabla^{\ell}(\mathbb{E}^{ji}_{\pm}-\mathbb{E}^{ij}_{\pm})\,dx\nonumber\\
&\quad+\int_{\mathbb{R}^3}\nabla^{\ell}\{\nabla_j[\mathbb{E}^{lk}_{\pm}\nabla_l\mathbb{E}^{ik}_{\pm}-u_{\pm}\cdot \nabla u^i_{\pm}+f_{\pm}(n_{\pm})\nabla_{i}n_{\pm}]\}^{\top}\cdot\nabla^{\ell}(\mathbb{E}^{ji}_{\pm}-\mathbb{E}^{ij}_{\pm})\,dx\nonumber\\
&\quad\quad-\int_{\mathbb{R}^3}\nabla^{\ell}\{\nabla_j[\tfrac{n_{\pm}}{1+n_{\pm}}(\mu_{\pm}\Delta u^i_{\pm}+(\mu_{\pm}+\lambda_{\pm})\nabla_i\diver  u_{\pm})]\}^{\top}\cdot\nabla^{\ell}(\mathbb{E}^{ji}_{\pm}-\mathbb{E}^{ij}_{\pm})\,dx\nonumber\\
&\lesssim\|\nabla^{\ell}[\mathbb{E}^{lk}_{\pm}\nabla_l\mathbb{E}^{ik}_{\pm}-u_{\pm}\cdot \nabla u^i_{\pm}+f_{\pm}(n_{\pm})\nabla_{i}n_{\pm}
-\tfrac{n_{\pm}}{1+n_{\pm}}(\mu_{\pm}\Delta u^i_{\pm}+(\mu_{\pm}+\lambda_{\pm})\nabla_i\diver  u_{\pm})]\|_{L^2}\nonumber\\
&\quad\quad\cdot\|\nabla^{\ell+1}(\mathbb{E}^{\top}_{\pm}-\mathbb{E}_{\pm})\|_{L^2}\nonumber\\
&\lesssim(\|\nabla^{\ell}\mathbb{E}_{\pm}\|_{L^6}\|\nabla \mathbb{E}_{\pm}\|_{L^3}+\|\nabla^{\ell+1}\mathbb{E}_{\pm}\|_{L^2}\|\mathbb{E}_{\pm}\|_{L^\infty})\|\nabla^{\ell+1}\mathbb{E}_{\pm}\|_{L^2}\nonumber\\
&\quad+(\|\nabla^{\ell}\mathbb{E}_{\pm}\|_{L^6}\|\nabla u_{\pm}\|_{L^3}+\|\nabla^{\ell+1}u_{\pm}\|_{L^2}\|u_{\pm}\|_{L^\infty})\|\nabla^{\ell+1}\mathbb{E}_{\pm}\|_{L^2}\nonumber\\
&\quad+(\|\nabla^{\ell}f_{\pm}(n_{\pm})\|_{L^6}\|\nabla n_{\pm}\|_{L^3}+\|\nabla^{\ell+1}n_{\pm}\|_{L^2}\|f_{\pm}(n_{\pm})\|_{L^\infty})\|\nabla^{\ell+1}\mathbb{E}_{\pm}\|_{L^2}\nonumber\\
&\quad+(\|\nabla^{\ell}n_{\pm}\|_{L^6}\|\nabla^2 u_{\pm}\|_{L^3}+\|\nabla^{\ell+2}u_{\pm}\|_{L^2}\|n_{\pm}\|_{L^\infty})\|\nabla^{\ell+1}\mathbb{E}_{\pm}\|_{L^2}\nonumber\\
&\lesssim\delta\|\nabla^{\ell+1}(n_{\pm},u_{\pm},\mathbb{E}_{\pm},\nabla u_{\pm})\|_{L^2}^2,
\end{align}
for $1\leq \ell\leq N-1$. For $\ell=0,$
\begin{align}
L_{3}&\lesssim(\|\mathbb{E}_{\pm}\|_{L^6}\|\nabla \mathbb{E}_{\pm}\|_{L^3}+\|\nabla \mathbb{E}_{\pm}\|_{L^2}\|\mathbb{E}_{\pm}\|_{L^\infty})\|\nabla \mathbb{E}_{\pm}\|_{L^2}\nonumber\\
&\quad+(\| \mathbb{E}_{\pm}\|_{L^6}\|\nabla u_{\pm}\|_{L^3}+\|\nabla u_{\pm}\|_{L^2}\|u_{\pm}\|_{L^\infty})\|\nabla \mathbb{E}_{\pm}\|_{L^2}\nonumber\\
&\quad+(\| f_{\pm}(n_{\pm})\|_{L^6}\|\nabla n_{\pm}\|_{L^3}+\|\nabla n_{\pm}\|_{L^2}\|f_{\pm}(n_{\pm})\|_{L^\infty})\|\nabla \mathbb{E}_{\pm}\|_{L^2}\nonumber\\
&\quad+(\| n_{\pm}\|_{L^\infty}\|\nabla^2 u_{\pm}\|_{L^2}+\|\nabla^{2}u_{\pm}\|_{L^2}\|n_{\pm}\|_{L^\infty})\|\nabla \mathbb{E}_{\pm}\|_{L^2}\nonumber\\
&\lesssim\delta\|\nabla (n_{\pm},u_{\pm},\mathbb{E}_{\pm},\nabla u_{\pm})\|_{L^2}^2.
\end{align}
By the definition of $\mathbb{R}^{ij}_{\pm},$ we have
\begin{align}
L_{4}&=-\int_{\mathbb{R}^3}\nabla^{\ell}\mathbb{R}_{\pm}\cdot\nabla^{\ell}(\mathbb{E}^{\top}_{\pm}-\mathbb{E}_{\pm})\,dx
\lesssim\delta\|\nabla^{\ell+1}\mathbb{E}_{\pm}\|_{L^2}^2.\label{3.78}
\end{align}
From \eqref{3.70}--\eqref{3.78} and the smallness of $\de$, \eqref{3.66} follows.
\end{proof}

Finally, we establish the estimates for $\mathbb{E}_{\pm}.$

\begin{Lemma}\label{le3.5}
Assume that
\begin{align*}
\|(n_{\pm},u_{\pm},\mathbb{E}_{\pm})\|_{H^2}+\|\nabla\phi\|_{L^2}\leq\delta\ll1 \quad\text{for} \quad N=2,
\end{align*}
or
\begin{align*}
\|(n_{\pm},u_{\pm},\mathbb{E}_{\pm})\|_{H^3}+\|\nabla\phi\|_{L^2}\leq\delta\ll1 \quad\text{for} \quad N\geq3.
\end{align*}
Then, for $0\leq \ell\leq N-1$, it
holds
\begin{align}\label{3.86}
\|\nabla^{\ell+1}\mathbb{E}_{\pm}\|_{L^{2}}^{2}\lesssim \|\nabla^{\ell+1}(n_{\pm},\mathbb{E}^{\top}_{\pm}-\mathbb{E}_{\pm})\|_{L^{2}}^{2}.
\end{align}
\end{Lemma}
\begin{proof}
From \eqref{id-4} and \eqref{3.67}, we obtain
\begin{align*}
\Delta\diver \mathbb{E}_{\pm}&=\nabla\diver \diver \mathbb{E}_{\pm}-\cur \cur \diver \mathbb{E}_{\pm}\\
&=\nabla\diver \diver (\mathbb{E}^{\top}_{\pm})-\cur \cur \diver \mathbb{E}_{\pm}\\
&=-\Delta\nabla n_{\pm}-\nabla\diver \diver (n_{\pm}\mathbb{E}_{\pm})-\cur (\Delta(\mathbb{E}_{\pm}-\mathbb{E}^{\top}_{\pm}))-\cur \mathbb{R}_{\pm}.
\end{align*}
By the property of Riesz transforms \cite{Grafakos2004}, we have
\begin{align}\label{3.87}
 \|\nabla^{\ell}\diver \mathbb{E}_{\pm}\|_{L^2}\lesssim\|\nabla^{\ell+1} n_{\pm}\|_{L^2}+\|\nabla^{\ell+1}(n_{\pm}\mathbb{E}_{\pm})\|_{L^2}+\|\nabla^{\ell+1}(\mathbb{E}^{\top}_{\pm}-\mathbb{E}_{\pm})\|_{L^2}
 +\|\nabla^{\ell}(\mathbb{E}_{\pm}\nabla \mathbb{E}_{\pm})\|_{L^2}.
\end{align}
Arguing as in the estimate of $Q_{12}$, we obtain                                                                                                                                                 \begin{align}\label{3.88}
 \|\nabla^{\ell+1}(n_{\pm}\mathbb{E}_{\pm})\|_{L^2}\lesssim\delta\|\nabla^{\ell+1}(n_{\pm},\mathbb{E}_{\pm})\|_{L^2},\quad\|\nabla^{\ell}(\mathbb{E}_{\pm}\nabla \mathbb{E}_{\pm})\|_{L^2}\lesssim\delta\|\nabla^{\ell+1}\mathbb{E}_{\pm}\|_{L^2}.
\end{align}
From \eqref{id-2} and $\mathbb{E}_{\pm}=\mathbb{F}_{\pm}-\mathbb{I}$, for all $t\ge0$,
\begin{align*}
\nabla_{k}\mathbb{E}^{ij}_{\pm}+\mathbb{E}^{lk}_{\pm}\nabla_{l}\mathbb{E}^{ij}_{\pm}
=\nabla_{j}\mathbb{E}^{ik}_{\pm}+\mathbb{E}^{lj}_{\pm}\nabla_{l}\mathbb{E}^{ik}_{\pm},
\end{align*}
which implies each non-zero component of $\cur \mathbb{E}_{\pm}$ is a higher-order term. Thus we have
\begin{align}\label{3.89}
\|\nabla^{\ell}\cur \mathbb{E}_{\pm}\|_{L^2}^2\lesssim\|\nabla^{\ell}(\mathbb{E}_{\pm}\nabla \mathbb{E}_{\pm})\|_{L^2}^2\lesssim\delta\|\nabla^{\ell+1}\mathbb{E}_{\pm}\|_{L^2}^2.
\end{align}
Consequently, from \eqref{3.87}--\eqref{3.89},
we obtain
\begin{align*}
\|\nabla^{\ell+1}\mathbb{E}_{\pm}\|_{L^2}^2\lesssim\|\nabla^{\ell}\diver \mathbb{E}_{\pm}\|_{L^2}^2+\|\nabla^{\ell}\cur \mathbb{E}_{\pm}\|_{L^2}^2                                                                           \lesssim\|\nabla^{\ell+1}(n_{\pm},\mathbb{E}^{\top}_{\pm}-\mathbb{E}_{\pm})\|_{L^{2}}^{2}+\delta\|\nabla^{\ell+1}\mathbb{E}_{\pm}\|_{L^2}^2.
\end{align*}
Hence, by the smallness of $\de$, \eqref{3.86} follows from the above inequality.
\end{proof}

\section{Negative Sobolev/Besov estimates}\label{se3}

In this section, we derive the evolution inequalities of the negative-order Sobolev and Besov norms of the solution to \eqref{2.1}. For homogeneous Sobolev spaces, to estimate the nonlinear terms, we restrict ourselves to $s\in (0,\frac32)$. Thus we establish the following lemma.
\begin{Lemma}\label{le4.1}
Assume that
\begin{align*}
\|(n_{\pm},u_{\pm},\mathbb{E}_{\pm})\|_{H^2}+\|\nabla\phi\|_{L^2}\leq\delta\ll1 \quad\text{for} \quad N=2,
\end{align*}
or
\begin{align*}
\|(n_{\pm},u_{\pm},\mathbb{E}_{\pm})\|_{H^3}+\|\nabla\phi\|_{L^2}\leq\delta\ll1 \quad\text{for} \quad N\geq3.
\end{align*}
Then, for $s\in (0,\frac12]$,
\begin{align}\label{4.1}
  &\frac{d}{dt}\|(n_{\pm},u_{\pm},\mathbb{E}_{\pm},\nabla\phi)\|_{\dot{H}^{-s}}^2+C\|\nabla u_{\pm}\|_{\dot{H}^{-s}}^2\nonumber\\
& \lesssim(\|n_{\pm}\|_{H^{2}}^{2}+\|\nabla \mathbb{E}_{\pm}\|_{H^{1}}^{2}+\|\nabla u_{\pm}\|_{H^{2}}^{2})\|(n_{\pm},u_{\pm},\mathbb{E}_{\pm},\nabla\phi)\|_{\dot{H}^{-s}},
\end{align}
and for $s\in (\frac12,\frac32)$,
\begin{align}\label{4.2}
\frac{d}{dt}&\|(n_{\pm},u_{\pm},\mathbb{E}_{\pm},\nabla\phi)\|_{\dot{H}^{-s}}^2+C\|\nabla u_{\pm}\|_{\dot{H}^{-s}}^2\nonumber\\
&\lesssim(\|n_{\pm}\|_{H^{2}}+\|\nabla(u_{\pm},\mathbb{E}_{\pm})\|_{H^{1}})^{\frac{5}{2}-s}(\|(n_{\pm},\mathbb{E}_{\pm})\|_{L^{2}}
+\|u_{\pm}\|_{H^{1}})^{s-\frac{1}{2}}
\|(n_{\pm},u_{\pm},\mathbb{E}_{\pm},\nabla\phi)\|_{\dot{H}^{-s}}.
\end{align}
\end{Lemma}
\begin{proof}
By employing $\Lambda^{-s}$ to Eqs. $\eqref{2.1}_{1}$--$\eqref{2.1}_{6}$ and taking the $L^2$ inner product of the resulting equations with $\Lambda^{-s}n_{-}, \Lambda^{-s}u^i_{-}, \Lambda^{-s}\mathbb{E}_{-}, \Lambda^{-s}n_{+}, \Lambda^{-s}u^i_{+}, \Lambda^{-s}\mathbb{E}_{+}$, respectively, summing them up, integrating by parts, and H\"{o}lder's inequality, we obtain
\begin{align}\label{4.3}
 &\frac{1}{2}\frac{d}{dt}\|(n_{\pm},u_{\pm},\mathbb{E}_{\pm})\|_{\dot{H}^{-s}}^2+\mu_{\pm}\|\nabla u_{\pm}\|_{\dot{H}^{-s}}^2+(\mu_{\pm}+\lambda_{\pm})
 \|\diver u_{\pm}\|_{\dot{H}^{-s}}^{2}\nonumber\\
 &-\int_{\mathbb{R}^{3}}\Lambda^{-s}\nabla_{i}\phi\cdot\Lambda^{-s} (u^{i}_{-}-u^{i}_{+})\,dx\nonumber\\
 &=\int_{\mathbb{R}^3}\Lambda^{-s}(-n_{\pm}\diver u_{\pm}-u_{\pm}\cdot\nabla n_{\pm})\cdot\Lambda^{-s}n_{\pm}+\Lambda^{-s}(\nabla u_{\pm}\mathbb{E}_{\pm}-u_{\pm}\cdot\nabla \mathbb{E}_{\pm}):\Lambda^{-s}\mathbb{E}_{\pm}\,dx\nonumber\\
 &\quad+\int_{\mathbb{R}^{3}}\Lambda^{-s}[\mathbb{E}^{jk}_{\pm}\nabla_j\mathbb{E}^{ik}_{\pm}-u_{\pm}\cdot\nabla u^{i}_{\pm}+f_{\pm}(n_{\pm})\nabla_{i}n_{\pm}-\tfrac{n_{\pm}}{1+n_{\pm}}(\mu_{\pm} \Delta u^{i}_{\pm}+(\mu_{\pm}+\lambda_{\pm})\nabla_i\diver u_{\pm})]\nonumber\\
 &\quad\quad\quad\cdot\Lambda^{-s}u^i_{\pm}\,dx\nonumber\\
 &\lesssim\|(n_{\pm}\diver u_{\pm}+u_{\pm}\cdot\nabla n_{\pm})\|_{\dot{H}^{-s}}\|n_{\pm}\|_{\dot{H}^{-s}}+\|(\nabla u_{\pm}\mathbb{E}_{\pm}-u_{\pm}\cdot\nabla \mathbb{E}_{\pm})\|_{\dot{H}^{-s}}\cdot\|\mathbb{E}_{\pm}\|_{\dot{H}^{-s}}\nonumber\\
 &\quad+\|[\mathbb{E}^{jk}_{\pm}\nabla_j\mathbb{E}^{ik}_{\pm}-u_{\pm}\cdot\nabla u^{i}_{\pm}+f_{\pm}(n_{\pm})\nabla_{i}n_{\pm}-\tfrac{n_{\pm}}{1+n_{\pm}}(\mu_{\pm} \Delta u^{i}_{\pm}+(\mu_{\pm}+\lambda_{\pm})\nabla_i\diver u_{\pm})]\|_{\dot{H}^{-s}}\nonumber\\
 &\quad\quad\quad\cdot\|u^i_{\pm}\|_{\dot{H}^{-s}}.
\end{align}
For the last term on the left-hand side of \eqref{4.3}, integration by parts together with  H\"{o}lder's inequality and $\eqref{2.1}_{1}$ yields
\begin{align}\label{4.4}
-&\int_{\mathbb{R}^{3}}\Lambda^{-s}\nabla_{i}\phi\cdot\Lambda^{-s} (u^{i}_{-}-u^{i}_{+})\,dx=\int_{\mathbb{R}^{3}}\Lambda^{-s}\phi\cdot\Lambda^{-s} \diver (u_{-}-u_{+})\,dx\nonumber\\
&=\int_{\mathbb{R}^3}-\Lambda^{-s}\phi\cdot\Lambda^{-s} \partial_{t}(n_{-}-n_{+})-\Lambda^{-s}\phi\cdot\Lambda^{-s}\diver (n_{-}u_{-})-\Lambda^{-s}\phi\cdot\Lambda^{-s}\diver (n_{+}u_{+})\,dx\nonumber\\
&=\int_{\mathbb{R}^{3}}-\Lambda^{-s}\phi\cdot\Lambda^{-s} \partial_{t}(\Delta\phi)+\Lambda^{-s}\nabla\phi\cdot\Lambda^{-s}(n_{-}u_{-})+\Lambda^{-s}\nabla\phi\cdot\Lambda^{-s}(n_{+}u_{+})\,dx\nonumber\\
&=\frac{1}{2}\frac{d}{dt}\int_{\mathbb{R}^{3}}|\Lambda^{-s}\nabla\phi|^{2}\,dx+\int_{\mathbb{R}^{3}}\Lambda^{-s}\nabla\phi\cdot\Lambda^{-s}(n_{-}u_{-})+\Lambda^{-s}\nabla\phi\cdot\Lambda^{-s}(n_{+}u_{+})\,dx\nonumber\\
&\geq \frac{1}{2}\frac{d}{dt} \|\nabla\phi\|_{\dot{H}^{-s}}^2-C\|\nabla\phi\|_{\dot{H}^{-s}}\|n_{-}u_{-}\|_{\dot{H}^{-s}}-C\|\nabla\phi\|_{\dot{H}^{-s}}\|n_{+}u_{+}\|_{\dot{H}^{-s}}.
\end{align}
In the case $s\in (0,\frac{1}{2}],$ we have $\frac{1}{2}+\frac{s}{3}<1$ and $\frac{3}{s}\geq6.$ Then, applying H\"{o}lder's inequality, Sobolev's inequality, Young's inequality, Lemma \ref{leA.1}, and Lemma \ref{leA.2} gives
\begin{align}\label{4.5}
 &\|n_{\pm}u_{\pm}\|_{\dot{H}^{-s}}\lesssim\|n_{\pm}u_{\pm}\|_{L^{\frac{1}{\frac12+\frac{s}{3}}}}\lesssim \|n_{\pm}\|_{L^{2}}\|u_{\pm}\|_{L^{\frac{3}{s}}}\nonumber\\
&\quad\lesssim\|n_{\pm}\|_{L^{2}}\|\nabla u_{\pm}\|_{L^{2}}^{\frac12+s}\|\nabla^{2}u_{\pm}\|_{L^{2}}^{\frac12-s}\lesssim \|n_{\pm}\|_{H^{2}}^{2}+\|\nabla u_{\pm}\|_{H^{1}}^{2}.
\end{align}
Moreover, the right-hand side of \eqref{4.3} can be estimated as follows:                                                                                      \begin{align}
 &\|n_{\pm}\diver u_{\pm}+u_{\pm}\cdot\nabla n_{\pm}\|_{\dot{H}^{-s}}\lesssim\|n_{\pm}\diver u_{\pm}+u_{\pm}\cdot\nabla n_{\pm}\|_{L^{\frac{1}{\frac12+\frac{s}{3}}}}\lesssim \|\nabla(n_{\pm},u_{\pm})\|_{L^{2}}\|(n_{\pm},u_{\pm})\|_{L^{\frac{3}{s}}}\nonumber\\
 &\qquad\lesssim\|\nabla(n_{\pm},u_{\pm})\|_{L^{2}}\|\nabla (n_{\pm},u_{\pm})\|_{L^{2}}^{\frac12+s}\|\nabla^{2}(n_{\pm},u_{\pm})\|_{L^{2}}^{\frac12-s}\lesssim \|\nabla (n_{\pm},u_{\pm})\|_{H^{1}}^{2};\label{4.6}\\
 &\|\nabla u_{\pm}\mathbb{E}_{\pm}-u_{\pm}\cdot\nabla \mathbb{E}_{\pm}\|_{\dot{H}^{-s}}\lesssim\|\nabla u_{\pm}\mathbb{E}_{\pm}-u_{\pm}\cdot\nabla \mathbb{E}_{\pm}\|_{L^{\frac{1}{\frac12+\frac{s}{3}}}}\lesssim \|\nabla(u_{\pm},\mathbb{E}_{\pm})\|_{L^{2}}\|(u_{\pm},\mathbb{E}_{\pm})\|_{L^{\frac{3}{s}}}\nonumber\\
 &\qquad\lesssim\|\nabla(u_{\pm},\mathbb{E}_{\pm})\|_{L^{2}}\|\nabla (u_{\pm},\mathbb{E}_{\pm})\|_{L^{2}}^{\frac12+s}\|\nabla^{2}(u_{\pm},\mathbb{E}_{\pm})\|_{L^{2}}^{\frac12-s}\lesssim \|\nabla (u_{\pm},\mathbb{E}_{\pm})\|_{H^{1}}^{2};\label{4.7}\\
 &\|\mathbb{E}^{jk}_{\pm}\nabla_j\mathbb{E}^{ik}_{\pm}-u_{\pm}\cdot\nabla u^{i}_{\pm}+f_{\pm}(n_{\pm})\nabla_{i}n_{\pm}-\tfrac{n_{\pm}}{1+n_{\pm}}(\mu_{\pm} \Delta u^{i}_{\pm}+(\mu_{\pm}+\lambda_{\pm})\nabla_i\diver u_{\pm})\|_{\dot{H}^{-s}}\nonumber\\
 &\quad\lesssim\|\mathbb{E}^{jk}_{\pm}\nabla_j\mathbb{E}^{ik}_{\pm}-u_{\pm}\cdot\nabla u^{i}_{\pm}+f_{\pm}(n_{\pm})\nabla_{i}n_{\pm}-\tfrac{n_{\pm}}{1+n_{\pm}}(\mu_{\pm} \Delta u^{i}_{\pm}+(\mu_{\pm}+\lambda_{\pm})\nabla_i\diver u_{\pm})\|_{L^{\frac{1}{\frac12+\frac{s}{3}}}}\nonumber\\
 &\quad\lesssim \|\nabla(n_{\pm},u_{\pm},\mathbb{E}_{\pm})\|_{L^{2}}\|(n_{\pm},u_{\pm},\mathbb{E}_{\pm})\|_{L^{\frac{3}{s}}}+\|\nabla^2u_{\pm}\|_{L^{2}}\|n_{\pm}\|_{L^{\frac{3}{s}}}\nonumber\\
 &\quad\lesssim\|\nabla(n_{\pm},u_{\pm},\mathbb{E}_{\pm})\|_{L^{2}}\|\nabla (n_{\pm},u_{\pm},\mathbb{E}_{\pm})\|_{L^{2}}^{\frac12+s}\|\nabla^{2}(n_{\pm},u_{\pm},\mathbb{E}_{\pm})\|_{L^{2}}^{\frac12-s}\nonumber\\
 &\quad\quad+\|\nabla^2u_{\pm}\|_{L^{2}}\|\nabla n_{\pm}\|_{L^{2}}^{\frac12+s}\|\nabla^{2}n_{\pm}\|_{L^{2}}^{\frac12-s}\nonumber\\
 &\quad\lesssim \|\nabla (n_{\pm},u_{\pm},\mathbb{E}_{\pm})\|_{H^{1}}^{2}.\label{4.8}
\end{align}
From \eqref{4.3}--\eqref{4.8}, we obtain \eqref{4.1}.
For the remaining case $s\in(\frac{1}{2}, \frac{3}{2}),$  we have $\frac{1}{2}+\frac{s}{3}<1$ and $2<\frac{3}{s}<6.$ Consequently, using H\"{o}lder's inequality, Sobolev's inequality, Young's inequality, Lemma \ref{leA.1}, and Lemma \ref{leA.2}, we deduce
\begin{align}\label{4.10}
 &\|n_{\pm}u_{\pm}\|_{\dot{H}^{-s}}\lesssim \|n_{\pm}\|_{L^{2}}\|u_{\pm}\|_{L^{\frac{3}{s}}}\lesssim\|n_{\pm}\|_{L^{2}}\| u_{\pm}\|_{L^{2}}^{s-\frac12}\|\nabla u_{\pm}\|_{L^{2}}^{\frac32-s}.
\end{align}
Furthermore, we have
\begin{align}
 &\|n_{\pm}\diver u_{\pm}+u_{\pm}\cdot\nabla n_{\pm}\|_{\dot{H}^{-s}}\lesssim\|n_{\pm}\diver u_{\pm}+u_{\pm}\cdot\nabla n_{\pm}\|_{L^{\frac{1}{\frac12+\frac{s}{3}}}}\lesssim \|\nabla(n_{\pm},u_{\pm})\|_{L^{2}}\|(n_{\pm},u_{\pm})\|_{L^{\frac{3}{s}}}\nonumber\\
&\qquad\lesssim\|\nabla(n_{\pm},u_{\pm})\|_{L^{2}}\| (n_{\pm},u_{\pm})\|_{L^{2}}^{s-\frac12}\|\nabla(n_{\pm},u_{\pm})\|_{L^{2}}^{\frac32-s}\lesssim \|(n_{\pm},u_{\pm})\|_{L^{2}}^{s-\frac12}\|\nabla (n_{\pm},u_{\pm})\|_{H^{1}}^{\frac52-s};\label{4.11}\\
 &\|\nabla u_{\pm}\mathbb{E}_{\pm}-u_{\pm}\cdot\nabla \mathbb{E}_{\pm}\|_{\dot{H}^{-s}}\lesssim\|\nabla u_{\pm}\mathbb{E}_{\pm}-u_{\pm}\cdot\nabla \mathbb{E}_{\pm}\|_{L^{\frac{1}{\frac12+\frac{s}{3}}}}\lesssim \|\nabla(u_{\pm},\mathbb{E}_{\pm})\|_{L^{2}}\|(u_{\pm},\mathbb{E}_{\pm})\|_{L^{\frac{3}{s}}}\nonumber\\
&\qquad\lesssim\|\nabla(u_{\pm},\mathbb{E}_{\pm})\|_{L^{2}}\| (u_{\pm},\mathbb{E}_{\pm})\|_{L^{2}}^{s-\frac12}\|\nabla(u_{\pm},\mathbb{E}_{\pm})\|_{L^{2}}^{\frac32-s}\lesssim \|(u_{\pm},\mathbb{E}_{\pm})\|_{L^{2}}^{s-\frac12}\|\nabla (u_{\pm},\mathbb{E}_{\pm})\|_{H^{1}}^{\frac52-s};\label{4.12}\\
 &\|\mathbb{E}^{jk}_{\pm}\nabla_j\mathbb{E}^{ik}_{\pm}-u_{\pm}\cdot\nabla u^{i}_{\pm}+f_{\pm}(n_{\pm})\nabla_{i}n_{\pm}-\tfrac{n_{\pm}}{1+n_{\pm}}(\mu_{\pm} \Delta u^{i}_{\pm}+(\mu_{\pm}+\lambda_{\pm})\nabla_i\diver u_{\pm})\|_{\dot{H}^{-s}}\nonumber\\
 &\quad\lesssim\|\mathbb{E}^{jk}_{\pm}\nabla_j\mathbb{R}^{ik}_{\pm}-u_{\pm}\cdot\nabla u^{i}_{\pm}+f_{\pm}(n_{\pm})\nabla_{i}n_{\pm}-\tfrac{n_{\pm}}{1+n_{\pm}}(\mu_{\pm} \Delta u^{i}_{\pm}+(\mu_{\pm}+\lambda_{\pm})\nabla_i\diver u_{\pm})\|_{L^{\frac{1}{\frac12+\frac{s}{3}}}}\nonumber\\
 &\quad\lesssim \|\nabla(n_{\pm},u_{\pm},\mathbb{E}_{\pm})\|_{L^{2}}\|(n_{\pm},u_{\pm},\mathbb{E}_{\pm})\|_{L^{\frac{3}{s}}}+\|\nabla^2u_{\pm}\|_{L^{2}}\|n_{\pm}\|_{L^{\frac{3}{s}}}\nonumber\\
 &\quad\lesssim\|\nabla(n_{\pm},u_{\pm},\mathbb{E}_{\pm})\|_{L^{2}}\| (n_{\pm},u_{\pm},\mathbb{E}_{\pm})\|_{L^{2}}^{s-\frac12}\|\nabla(n_{\pm},u_{\pm},\mathbb{E}_{\pm})\|_{L^{2}}^{\frac32-s}\nonumber\\
 &\quad\quad+\|\nabla^2u_{\pm}\|_{L^{2}}\| n_{\pm}\|_{L^{2}}^{s-\frac12}\|\nabla n_{\pm}\|_{L^{2}}^{\frac32-s}\nonumber\\
 &\quad\lesssim \|(n_{\pm},u_{\pm},\mathbb{E}_{\pm})\|_{L^{2}}^{s-\frac12}\|\nabla (n_{\pm},u_{\pm},\mathbb{E}_{\pm})\|_{H^{1}}^{\frac52-s}.\label{4.13}
\end{align}
From \eqref{4.3}--\eqref{4.4} and \eqref{4.10}--\eqref{4.13}, we obtain \eqref{4.2}. This completes the proof of Lemma \ref{le4.1}.
\end{proof}

For homogeneous Besov spaces, to estimate the nonlinear terms, we need to restrict $s\in (0,\frac32]$. Thus we present the following lemma.

\begin{Lemma}\label{le4.2}
Assume that
\begin{align*}
\|(n_{\pm},u_{\pm},\mathbb{E}_{\pm})\|_{H^2}+\|\nabla\phi\|_{L^2}\leq\delta\ll1 \quad\text{for} \quad N=2,
\end{align*}
or
\begin{align*}
\|(n_{\pm},u_{\pm},\mathbb{E}_{\pm})\|_{H^3}+\|\nabla\phi\|_{L^2}\leq\delta\ll1 \quad\text{for} \quad N\geq3.
\end{align*}
Then, for $s\in (0,\frac12]$,
\begin{align}\label{4.15}
  \frac{d}{dt}&\|(n_{\pm},u_{\pm},\mathbb{E}_{\pm},\nabla\phi)\|_{\dot{B}_{2,\infty}^{-s}}^2+C\|\nabla u_{\pm}\|_{\dot{B}_{2,\infty}^{-s}}^2\nonumber\\
 &\lesssim(\|n_{\pm}\|_{H^{2}}^{2}+\|\nabla \mathbb{E}_{\pm}\|_{H^{1}}^{2}+\|\nabla u_{\pm}\|_{H^{2}}^{2})
  \|(n_{\pm},u_{\pm},\mathbb{E}_{\pm},\nabla\phi)\|_{\dot{B}_{2,\infty}^{-s}},
\end{align}
and for $s\in (\frac12,\frac32]$,
\begin{align}\label{4.16}
 \frac{d}{dt}&\|(n_{\pm},u_{\pm},\mathbb{E}_{\pm},\nabla\phi)\|_{\dot{B}_{2,\infty}^{-s}}^2+C\|\nabla u_{\pm}\|_{\dot{B}_{2,\infty}^{-s}}^2\nonumber\\
 &\lesssim(\|n_{\pm}\|_{H^{2}}+\|\nabla(u_{\pm},\mathbb{E}_{\pm})\|_{H^{1}})^{\frac{5}{2}-s}(\|(n_{\pm},\mathbb{E}_{\pm})\|_{L^{2}}+\|u_{\pm}\|_{H^{1}})^{s-\frac{1}{2}}
 \|(n_{\pm},u_{\pm},\mathbb{E}_{\pm},\nabla\phi)\|_{\dot{B}_{2,\infty}^{-s}}.
\end{align}
\end{Lemma}
\begin{proof}

We apply the $\dot{\Delta}_l$ energy estimate of Eqs. $\eqref{2.1}_{1}$--$\eqref{2.1}_{6}$, multiply by $2^{-2sl}$, and take the supremum over
$l\in \mathbb{Z}$. This yields
\begin{align*}
   \frac12& \frac{d}{dt}\|(n_{\pm},u_{\pm},\mathbb{E}_{\pm})\|_{\dot{B}^{-s}_{2,\infty}}^2 +\mu_{\pm}\|\nabla u_{\pm}\|_{\dot{B}^{-s}_{2,\infty}}^2 +(\mu_{\pm}+\lambda_{\pm})\|\diver u_{\pm}\|_{\dot{B}^{-s}_{2,\infty}}^2
   \nonumber\\
   &\quad+\sup_{l\in \mathbb{Z}}2^{-2sl} \left(-\int_{\mathbb{R}^{3}}\dot{\Delta}_l\nabla_{i}\phi\cdot\dot{\Delta}_l (u^{i}_{-}-u^{i}_{+})\,dx\right)\nonumber\\
   &\leq\sup_{l\in \mathbb{Z}}2^{-2sl} \left(\int_{\mathbb{R}^{3}}\dot{\Delta}_l(-n_{\pm}\diver u_{\pm}-u_{\pm}\cdot\nabla n_{\pm})\cdot\dot{\Delta}_ln_{\pm}\,dx\right)
   \nonumber\\
   &\quad+\sup_{l\in \mathbb{Z}} 2^{-2sl}\left(\int_{\mathbb{R}^{3}}\dot{\Delta}_l(\nabla u_{\pm}\mathbb{E}_{\pm}-u_{\pm}\cdot\nabla \mathbb{E}_{\pm})\cdot\dot{\Delta}_l\mathbb{E}_{\pm}\,dx\right)\nonumber\\
   &\quad+\sup_{l\in \mathbb{Z}}2^{-2sl} \left(\int_{\mathbb{R}^{3}}\dot{\Delta}_l(\mathbb{E}^{jk}_{\pm}\nabla_j\mathbb{E}^{ik}_{\pm}-u_{\pm}\cdot\nabla u^{i}_{\pm}+f_{\pm}(n_{\pm})\nabla_{i}n_{\pm})\cdot\dot{\Delta}_lu^i_{\pm}\,dx\right)\nonumber\\
   &\quad+\sup_{l\in \mathbb{Z}}2^{-2sl} \left(\int_{\mathbb{R}^{3}}\dot{\Delta}_l(-\tfrac{n_{\pm}}{1+n_{\pm}}(\mu_{\pm} \Delta u^{i}_{\pm}+(\mu_{\pm}+\lambda_{\pm})\nabla_i\diver u_{\pm}))\cdot\dot{\Delta}_lu^i_{\pm}\,dx\right)\nonumber\\
   &\lesssim\|(-n_{\pm}\diver u_{\pm}-u_{\pm}\cdot\nabla n_{\pm})\|_{\dot{B}^{-s}_{2,\infty}}\|n_{\pm}\|_{\dot{B}^{-s}_{2,\infty}}+\|(\nabla u_{\pm}\mathbb{E}_{\pm}-u_{\pm}\cdot\nabla \mathbb{E}_{\pm})\|_{\dot{B}^{-s}_{2,\infty}}\cdot\| \mathbb{E}_{\pm}\|_{\dot{B}^{-s}_{2,\infty}}\nonumber\\
   &\quad+\|[\mathbb{E}^{jk}_{\pm}\nabla_j\mathbb{E}^{ik}_{\pm}-u_{\pm}\cdot\nabla u^{i}_{\pm}+f_{\pm}(n_{\pm})\nabla_{i}n_{\pm}-\tfrac{n_{\pm}}{1+n_{\pm}}(\mu_{\pm} \Delta u^{i}_{\pm}+(\mu_{\pm}+\lambda_{\pm})\nabla_i\diver u_{\pm})]
   \|_{\dot{B}^{-s}_{2,\infty}}\nonumber\\
   &\quad\quad\cdot\|u^i_{\pm}\|_{\dot{B}^{-s}_{2,\infty}}.
\end{align*}
For the term $-\sup_{l\in \mathbb{Z}}2^{-2sl} \int_{\mathbb{R}^{3}}\dot{\Delta}_l\nabla_{i}\phi\cdot\dot{\Delta}_l (u^{i}_{-}-u^{i}_{+})\,dx,$ we have
\begin{align*}
&-\sup_{l\in \mathbb{Z}}2^{-2sl} \int_{\mathbb{R}^{3}}\dot{\Delta}_l\nabla_{i}\phi\cdot\dot{\Delta}_l (u^{i}_{-}-u^{i}_{+})\,dx\nonumber\\
&=\sup_{l\in \mathbb{Z}}2^{-2sl} \int_{\mathbb{R}^{3}}\dot{\Delta}_l\phi\cdot\dot{\Delta}_l \diver (u_{-}-u_{+})\,dx\nonumber\\
&=\sup_{l\in \mathbb{Z}}2^{-2sl} \int_{\mathbb{R}^{3}}-\dot{\Delta}_l\phi\cdot\dot{\Delta}_l \partial_{t}(n_{-}-n_{+})-\dot{\Delta}_l\phi\cdot\dot{\Delta}_l \diver (n_{-}u_{-})-\dot{\Delta}_l\phi\cdot\dot{\Delta}_l \diver (n_{+}u_{+})\,dx\nonumber\\
&=\frac{1}{2}\frac{d}{dt}\sup_{l\in \mathbb{Z}}2^{-2sl} \int_{\mathbb{R}^{3}}|\dot{\Delta}_l\nabla\phi|^2\,dx+\sup_{l\in \mathbb{Z}}2^{-2sl} \int_{\mathbb{R}^{3}}\dot{\Delta}_l\nabla\phi\cdot\dot{\Delta}_l (n_{-}u_{-})\,dx\nonumber\\
&\quad+\sup_{l\in \mathbb{Z}}2^{-2sl} \int_{\mathbb{R}^{3}}\dot{\Delta}_l\nabla\phi\cdot\dot{\Delta}_l (n_{+}u_{+})\,dx\nonumber\\
&\geq\frac{1}{2}\frac{d}{dt}\|\nabla\phi\|_{\dot{B}^{-s}_{2,\infty}}^2-\sup_{l\in \mathbb{Z}}2^{-sl} \|\dot{\Delta}_l\nabla\phi\|_{L^2}\cdot\sup_{l\in \mathbb{Z}}2^{-sl} \|\dot{\Delta}_l (n_{-}u_{-})\|_{L^2}\nonumber\\
&\quad-\sup_{l\in \mathbb{Z}}2^{-sl} \|\dot{\Delta}_l\nabla\phi\|_{L^2}\cdot\sup_{l\in \mathbb{Z}}2^{-sl} \|\dot{\Delta}_l (n_{+}u_{+})\|_{L^2}\nonumber\\
&\geq\frac{1}{2}\frac{d}{dt}\|\nabla\phi\|_{\dot{B}^{-s}_{2,\infty}}^2-C\|\nabla\phi\|_{\dot{B}^{-s}_{2,\infty}}\|n_{-}u_{-}\|_{\dot{B}^{-s}_{2,\infty}}
-C\|\nabla\phi\|_{\dot{B}^{-s}_{2,\infty}}\|n_{+}u_{+}\|_{\dot{B}^{-s}_{2,\infty}}.
\end{align*}
The proof of Lemma \ref{le4.2} is similar to that of Lemma \ref{le4.1}, except that we replace Lemma \ref{leA.2} with Lemma \ref{leA.3} to estimate the $\dot{B}^{-s}_{2,\infty}$ ($0<s\leq\frac{3}{2}$) norm. Hence we arrive at \eqref{4.15}--\eqref{4.16}, which completes the proof of Lemma \ref{le4.2}.
\end{proof}

\section{Proof of Theorem \ref{th1.1}}\label{se4}

In this section, we prove that the Cauchy problem \eqref{2.1} (or \eqref{1.1}) admits a unique global solution.
To begin, we recall the local existence and uniqueness of the solution of \eqref{2.1} and refer to \cite{Matsumura-Nishida1980} for the proof (which we omit here).
\begin{Proposition}\label{Prop2.1}
Let $(n_{0\pm}, u_{0\pm}, \mathbb{E}_{0\pm}, \nabla\phi_{0})\in H^{N}(\mathbb{R}^{3})$ for an integer $N\geq2$, $\nabla\phi_0\in L^2(\mathbb{R}^{3})$  and $\inf_{x\in\mathbb{R}^{3}}\{n_{0\pm}(x)+1\}>0.$ Then there exists $T>0$ so that the Cauchy problem (\ref{2.1}) admits a unique solution $(n_{\pm},u_{\pm},\mathbb{E}_{\pm},\nabla\phi)$ satisfying
\begin{align*}
n_{\pm},\mathbb{E}_{\pm},\nabla\phi\in C^{0}(0,T;H^N(\mathbb{R}^{3}))\cap C^{1}(0,T;H^{N-1}(\mathbb{R}^{3})),
\end{align*}
\begin{align*}
u_{\pm}\in C^{0}(0,T;H^N(\mathbb{R}^{3}))\cap C^{1}(0,T;H^{N-2}(\mathbb{R}^{3})).
\end{align*}
Furthermore, one has
\begin{align*}
\begin{cases}
\sup_{0\leq t\leq T}\|(n_{\pm},u_{\pm},\mathbb{E}_{\pm},\nabla\phi)(t)\|_{H^N}\lesssim\|(n_{0\pm},u_{0\pm},\mathbb{E}_{0\pm},\nabla\phi_0)\|_{H^N},\\
\inf_{x\in\mathbb{R}^{3},0\leq t\leq T}\{n_{\pm}(x,t)+1\}>0.
\end{cases}
\end{align*}
\end{Proposition}

\textbf{Step 1.} Global existence and uniqueness for small initial data.

We first close the energy estimates derived in \ref{se3} at each derivative level $\ell$.
Let $N\geq3,$ and $0\leq\kappa_{1}\leq \kappa_{2}-1$ with $3\leq \kappa_{2}\leq N.$ Since $\delta>0$ is sufficiently small, we sum the following estimates: \eqref{3.1} of Lemma \ref{le3.1} for $\ell=\kappa_1,\dots,\kappa_2-1$; \eqref{3.25} of Lemma \ref{le3.2} for $\ell=\kappa_1+1,\dots,\kappa_2$; \eqref{3.50}
of Lemma \ref{le3.3} for $\ell=\kappa_1,\dots,\kappa_2-1$; and \eqref{3.66} of Lemma \ref{le3.4} for $\ell=\kappa_1,\dots,\kappa_2-1$. Then we obtain
\begin{align}
& \sum_{\ell=\kappa_1}^{\kappa_2-1} \left(\frac{d}{dt}\|\nabla^{\ell}(n_{\pm},u_{\pm},\mathbb{E}_{\pm},\nabla\phi)\|_{L^2}^{2}+C\|\nabla^{\ell+1}u_{\pm}\|_{L^2}^{2}\right)\lesssim \sum_{\ell=\kappa_1}^{\kappa_2-1}\delta\|\nabla^{\ell+1}(n_{\pm},\mathbb{E}_{\pm},\nabla\phi)\|_{L^2}^{2};\label{5.1}\\
&\sum_{\ell=\kappa_1+1}^{\kappa_2} \left(\frac{d}{dt}\|\nabla^{\ell}(n_{\pm},u_{\pm},\mathbb{E}_{\pm},\nabla\phi)\|_{L^2}^{2}+C\|\nabla^{\ell+1}u_{\pm}\|_{L^2}^{2}\right)\lesssim \sum_{\ell=\kappa_1+1}^{\kappa_2}\delta\|\nabla^{\ell}(n_{\pm},u_{\pm},\mathbb{E}_{\pm})\|_{L^2}^{2};\label{5.2}\\
&\sum_{\ell=\kappa_1}^{\kappa_2-1}\left(\frac{d}{dt}\int_{\mathbb{R}^{3}}\nabla^{\ell}u_{\pm}\cdot\nabla^{\ell+1}n_{\pm}\,dx
+C\|\nabla^{\ell+1}n_{\pm}\|_{L^2}^{2}
 +C\|\nabla^{\ell}\Delta\phi\|_{L^2}^{2}\right)\nonumber\\
&\quad\lesssim \sum_{\ell=\kappa_1}^{\kappa_2-1}\left(\|\nabla^{\ell+1}(u_{\pm},\nabla u_{\pm})\|_{L^{2}}^{2}
+\delta\|\nabla^{\ell+1}\mathbb{E}_{\pm}\|_{L^2}^{2}\right);\label{5.3}\\
&\sum_{\ell=\kappa_1}^{\kappa_2-1}\left(\frac{d}{dt}\int_{\mathbb{R}^3}\nabla^{\ell}(\nabla u_{\pm}-(\nabla u_{\pm})^{\top})\cdot \nabla^{\ell}(\mathbb{E}_{\pm}-\mathbb{E}^{\top}_{\pm})\,dx+C\|\nabla^{\ell+1}(\mathbb{E}^{\top}_{\pm}-\mathbb{E}_{\pm})\|_{L^{2}}^{2}\right)\nonumber\\
&\quad\lesssim\sum_{\ell=\kappa_1}^{\kappa_2-1}\left(\|\nabla^{\ell+1}(u_{\pm}, \nabla u_{\pm})\|_{L^{2}}^{2}+\delta\|\nabla^{\ell+1}(n_{\pm},\mathbb{E}_{\pm})\|_{L^{2}}^{2}\right).\label{5.4}
\end{align}
Summing \eqref{5.3} and \eqref{5.4} gives
\begin{align}\label{5.5}
\sum_{\ell=\kappa_1}^{\kappa_2-1}&\left[\frac{d}{dt}\int_{\mathbb{R}^{3}}\nabla^{\ell}u_{\pm}\cdot\nabla^{\ell+1}n_{\pm}\,dx+
\frac{d}{dt}\int_{\mathbb{R}^3}\nabla^{\ell}(\nabla u_{\pm}-(\nabla u_{\pm})^{\top})\cdot \nabla^{\ell}(\mathbb{E}_{\pm}-\mathbb{E}^{\top}_{\pm})\,dx\right]
\nonumber\\
&\quad+\sum_{\ell=\kappa_1}^{\kappa_2-1}\left(C\|\nabla^{\ell+1}n_{\pm}\|_{L^2}^{2}
 +C\|\nabla^{\ell}\Delta\phi\|_{L^2}^{2}+C\|\nabla^{\ell+1}(\mathbb{E}^{\top}_{\pm}-\mathbb{E}_{\pm})\|_{L^{2}}^{2}\right)
 \nonumber\\
&\lesssim\sum_{\ell=\kappa_1}^{\kappa_2}
\|\nabla^{\ell+1}u_{\pm}\|_{L^{2}}^{2}+\sum_{\ell=\kappa_1}^{\kappa_2-1}\delta\|\nabla^{\ell+1}(n_{\pm},\mathbb{E}_{\pm})\|_{L^{2}}^{2}.
\end{align}
Adding \eqref{5.1}--\eqref{5.2} to $\eqref{5.5}\times\delta$, since $\delta$ is small, we have
\begin{align*}
&\frac{d}{dt}\left(\sum_{\ell=\kappa_1}^{\kappa_2}\|\nabla^{\ell}(n_{\pm},u_{\pm},\mathbb{E}_{\pm},\nabla\phi)\|_{L^2}^{2}\right)
\nonumber\\
&\quad+\frac{d}{dt}\left\{\sum_{\ell=\kappa_1}^{\kappa_2-1}\delta\left[\int_{\mathbb{R}^3}\nabla^{\ell}u_{\pm}\cdot\nabla^{\ell+1}n_{\pm}\,dx+
\int_{\mathbb{R}^{3}}\nabla^{\ell}(\nabla u_{\pm}-(\nabla u_{\pm})^{\top})\cdot \nabla^{\ell}(\mathbb{E}_{\pm}-\mathbb{E}^{\top}_{\pm})\,dx\right]\right\} \nonumber\\
&\quad+C\left[\sum_{\ell=\kappa_1+1}^{\kappa_2+1}\|\nabla^{\ell}u_{\pm}\|_{L^2}^{2}+\sum_{\ell=\kappa_1+1}^{\kappa_2}
\|\nabla^{\ell}(\mathbb{E}^{\top}_{\pm}-\mathbb{E}_{\pm})\|_{L^{2}}^{2}+\sum_{\ell=\kappa_1+1}^{\kappa_2}\|\nabla^{\ell}n_{\pm}\|_{L^{2}}^{2}+\sum_{\ell=\kappa_1}^{\kappa_2-1}\|\nabla^{\ell}\Delta\phi\|_{L^{2}}^{2}\right]\nonumber\\
&\lesssim\sum_{\ell=\kappa_1+1}^{\kappa_2+1}\delta\|\nabla^{\ell}u_{\pm}\|_{L^2}^{2}+\sum_{\ell=\kappa_1+1}^{\kappa_2}
\delta\|\nabla^{\ell}\mathbb{E}_{\pm}\|_{L^{2}}^{2}+\sum_{\ell=\kappa_1+1}^{\kappa_2}
\delta\|\nabla^{\ell}n_{\pm}\|_{L^{2}}^{2}+\sum_{\ell=\kappa_1}^{\kappa_2-1}\delta\|\nabla^{\ell}\Delta\phi\|_{L^{2}}^{2},
\end{align*}
with $$\|\nabla^{\ell+1}\nabla\phi\|_{L^2}^2=\|\nabla^{\ell}\Delta\phi\|_{L^2}^2.$$
Consequently, using \eqref{3.86} of Lemma \ref{le3.5}, we obtain
\begin{align*}
\frac{d}{dt}&\left(\sum_{\ell=\kappa_1}^{\kappa_2}\|\nabla^{\ell}(n_{\pm},u_{\pm},\mathbb{E}_{\pm},\nabla\phi)\|_{L^2}^{2}\right)
\nonumber\\
&+\frac{d}{dt}\left\{\sum_{\ell=\kappa_1}^{\kappa_2-1}\delta\left[\int_{\mathbb{R}^3}\nabla^{\ell}u_{\pm}\cdot\nabla^{\ell+1}n_{\pm}\,dx+
\int_{\mathbb{R}^{3}}\nabla^{\ell}(\nabla u_{\pm}-(\nabla u_{\pm})^{\top})\cdot \nabla^{\ell}(\mathbb{E}_{\pm}-\mathbb{E}^{\top}_{\pm})\,dx\right]\right\} \nonumber\\
&+C\left[\sum_{\ell=\kappa_1+1}^{\kappa_2+1}\|\nabla^{\ell}u_{\pm}\|_{L^2}^{2}+\sum_{\ell=\kappa_1+1}^{\kappa_2}
\|\nabla^{\ell}\mathbb{E}_{\pm}\|_{L^{2}}^{2}+\sum_{\ell=\kappa_1+1}^{\kappa_2}\|\nabla^{\ell}n_{\pm}\|_{L^{2}}^{2}+\sum_{\ell=\kappa_1}^{\kappa_2-1}\|\nabla^{\ell}\Delta\phi\|_{L^{2}}^{2}\right]\leq0.
\end{align*}
For simplicity, we define the temporal energy functional for $t\geq0$ as
\begin{align*}
D_{\kappa_1}^{\kappa_2}(t)&:=\sum_{\ell=\kappa_1}^{\kappa_2}C^{-1}\|\nabla^{\ell}(n_{\pm},u_{\pm},\mathbb{E}_{\pm},\nabla\phi)\|_{L^2}^{2}\\
&\quad+\sum_{\ell=\kappa_1}^{\kappa_2-1}
\delta C^{-1}\left[\int_{\mathbb{R}^3}\nabla^{\ell}u_{\pm}\cdot\nabla^{\ell+1}n_{\pm}\,dx+
\int_{\mathbb{R}^{3}}\nabla^{\ell}(\nabla u_{\pm}-(\nabla u_{\pm})^{\top})\cdot \nabla^{\ell}(\mathbb{E}_{\pm}-\mathbb{E}^{\top}_{\pm})\,dx\right].
\end{align*}
It is straightforward to verify that
$$D_{\kappa_1}^{\kappa_2}(t)\sim \|\nabla^{\kappa_1}(n_{\pm},u_{\pm},\mathbb{E}_{\pm},\nabla\phi)\|_{H^{\kappa_2-\kappa_1}}^{2}$$
for $0\leq \kappa_1\leq\kappa_2-1.$
Thus we have
\begin{align}\label{5.6}
&\frac{d}{dt}D_{\kappa_1}^{\kappa_2}(t)+\|\nabla^{\kappa_1+1}u_{\pm}\|_{H^{\kappa_2-\kappa_1}}^2+\|\nabla^{\kappa_1} \Delta\phi\|_{H^{\kappa_2-\kappa_1-1}}^2+\|\nabla^{\kappa_1+1}(n_{\pm},\mathbb{E}_{\pm})\|
_{H^{\kappa_2-\kappa_1-1}}^2\leq0.
\end{align}
Taking $\kappa_1=0$ and $\kappa_2=2, 3$ in the above inequality and integrating it with respect to time yields
\[D_{0}^{2}(t)+\int_{0}^t(\|\nabla u_{\pm}(\tau)\|_{H^{2}}^{2}+\|\Delta\phi(\tau)\|_{H^{1}}^{2}+\|\nabla (n_{\pm},\mathbb{E}_{\pm})(\tau)\|_{H^{1}}^{2})\,d\tau\lesssim D_{0}^{2}(0),\]
and
\[D_{0}^{3}(t)+\int_{0}^t(\|\nabla u_{\pm}(\tau)\|_{H^{3}}^{2}+\|\Delta\phi(\tau)\|_{H^{2}}^{2}+\|\nabla (n_{\pm},\mathbb{E}_{\pm})(\tau)\|_{H^{2}}^{2})\,d\tau\lesssim D_{0}^{3}(0).\]
It is clear that from the above inequalities, we can close the a priori estimates $\|(n_{\pm},u_{\pm},\mathbb{E}_{\pm})(t)\|_{H^2}+\|\nabla\phi(t)\|_{L^2}\leq\delta\ll1$, $\|(n_{\pm},u_{\pm},\mathbb{E}_{\pm})(t)\|_{H^3}+\|\nabla\phi(t)\|_{L^2}\leq\delta\ll1$
due to the smallness of  $\|(n_{0\pm},u_{0\pm},\mathbb{E}_{0\pm})\|_{H^2}+\|\nabla\phi_0\|_{L^2}$, $\|(n_{0\pm},u_{0\pm},\mathbb{E}_{0\pm})\|_{H^3}+\|\nabla\phi_0\|_{L^2}$, respectively. Then by the a priori estimates and a standard continuity argument, we can extend the local solution given by Proposition \ref{Prop2.1} uniquely to the global one. The energy inequality \eqref{1.2} in Theorem \ref{th1.1} is obtained by taking $\kappa_1=0$ and $2\leq\kappa_2\leq N$ in \eqref{5.6} and integrating directly in time.

\textbf{Step 2.} Optimal decay rates for spatial derivatives of orders $0\leq\ell\leq N-1$.

We now prove the optimal time decay rates \eqref{1.5} and \eqref{1.6} in Theorem \ref{th1.1}. Suppose \eqref{1.3} or \eqref{1.4} holds. Applying Lemma \ref{leA.4} or Lemma \ref{leA.5} yields
\[\|\nabla^{\ell}f\|_{L^{2}}\leq \|f\|_{\dot{H}^{-s}}^{\frac{1}{\ell+1+s}}\|\nabla^{\ell+1}f\|_{L^2}^{\frac{\ell+s}{\ell+1+s}}
\lesssim\|\nabla^{\ell+1}f\|_{L^2}^{\frac{\ell+s}{\ell+1+s}},\]
or
\[\|\nabla^{\ell}f\|_{L^{2}}\leq \|f\|_{\dot{B}_{2,\infty}^{-s}}^{\frac{1}{\ell+1+s}}\|\nabla^{\ell+1}f\|_{L^2}^{\frac{\ell+s}{\ell+1+s}}
\lesssim\|\nabla^{\ell+1}f\|_{L^2}^{\frac{\ell+s}{\ell+1+s}}\]
for $\ell=0,1,\dots,N-1,$ respectively, which together with \eqref{1.2} gives that
\begin{align}\label{5.7}
\|\nabla^{\ell}(n_{\pm},u_{\pm},\mathbb{E}_{\pm},\nabla\phi)\|_{H^{N-\ell}}^{2(1+\frac{1}{\ell+s})}\lesssim \|\nabla^{\ell+1}(n_{\pm},u_{\pm},\mathbb{E}_{\pm},\nabla\phi)\|_{H^{N-\ell-1}}^{2}
\end{align}
for $\ell=0,1,\dots,N-1.$
A straightforward computation shows that
\begin{align*}
\begin{cases}
\|\nabla^{\kappa_1}\Delta\phi\|_{H^{\kappa_2-\kappa_1}}^2=\|\nabla^{\kappa_1+1}
\nabla\phi\|_{H^{\kappa_2-\kappa_1}}^2,\\
\|\nabla^{\kappa_1}\nabla\phi\|_{H^{\kappa_2-\kappa_1}}^{2(1+\frac{1}{\ell+s})}
\lesssim\|\nabla^{\kappa_1+1}
\nabla\phi\|_{H^{\kappa_2-\kappa_1-1}}^2\lesssim\|\nabla^{\kappa_1}\Delta\phi\|_{H^{\kappa_2-\kappa_1-1}}^2
.
\end{cases}
\end{align*}
Substituting \eqref{5.7} into \eqref{5.6} yields
\begin{align*}
\frac{d}{dt}D_{\ell}^{N}(t)+C[D_{\ell}^{N}(t)]^{1+\frac{1}{\ell+s}}\leq0.
\end{align*}
Solving this differential inequality directly, we obtain
\begin{align}\label{5.8'}
D_{\ell}^{N}(t)\leq C_0(1+t)^{-(\ell+s)}
\end{align}
for $\ell=0,1,\dots,N-1.$ Thus we have the decay rates \eqref{1.5} for $\ell=0,1,\dots,N-1$. By $\Delta\phi=\rho_{-}-\rho_{+},$ it follows that for $\ell=0,1,\dots,N-2,$
\begin{align*}
\|\nabla^{\ell}(\rho_{-}-\rho_{+})\|_{H^{N-\ell-1}}=\|\nabla^{\ell}\Delta\phi\|_{H^{N-\ell-1}}
\lesssim\|\nabla^{\ell+1}\nabla\phi\|_{H^{N-\ell-1}}
\leq C_0(1+t)^{-\frac{\ell+1+s}{2}},
\end{align*}
which are exactly the decay rates \eqref{1.6}.

\textbf{Step 3.} Optimal decay rates for spatial derivatives of order $N$.

\begin{Lemma}\label{le5.1}
Under the same assumptions as in Theorem \ref{th1.1}, for any fixed $0<\epsilon_{0}<1$, we have
\begin{align}\label{5.9'}
  &(1+t)^{N+s-1}\|\nabla^{N-1}(n_{\pm},u_{\pm},\mathbb{E}_{\pm},\nabla\phi)\|_{H^1}^2\nonumber\\
&\quad+(1+t)^{-\epsilon_{0}}\int_{0}^{t}(1+\tau)^{N+s+\epsilon_{0}-1}(\|\nabla^{N} u_{\pm}\|_{H^1}^2+\|\nabla^{N-1}\Delta\phi\|_{L^{2}}^2+\|\nabla^{N}(n_{\pm},\mathbb{E}_{\pm})\|
_{L^{2}}^2)\,d\tau\leq C_0,
\end{align}
where $C_0$ is a constant independent of $t$.
\end{Lemma}
\begin{proof}
Taking $\kappa_1=N-1$ and $\kappa_2=N$, we obtain
\begin{align}\label{5.10}
&\frac{d}{dt}D_{N-1}^{N}(t)+\|\nabla^{N}u_{\pm}\|_{H^{1}}^2+\|\nabla^{N-1} \Delta\phi\|_{L^{2}}^2+\|\nabla^{N}(n_{\pm},\mathbb{E}_{\pm})\|
_{L^{2}}^2\leq0.
\end{align}
Since $D_{\kappa_1}^{\kappa_2}(t) $ is equivalent to $\|\nabla^{\kappa_1}(n_{\pm},u_{\pm},\mathbb{E}_{\pm},\nabla\phi)\|_{H^{\kappa_2-\kappa_1}}^{2}$ for $0\leq \kappa_1\leq\kappa_2-1$,
multiplying \eqref{5.10} by $(1+t)^{N+s+\epsilon_0-1}$ and using the decay rate \eqref{5.8'} (with $\ell=N-1$), we obtain
\begin{align}\label{5.11}
&\frac{d}{dt}\{(1+t)^{N+s+\epsilon_0-1}D_{N-1}^{N}(t)\}\nonumber\\
&\quad+(1+t)^{N+s+\epsilon_0-1}(\|\nabla^{N}u_{\pm}\|_{H^{1}}^2+\|\nabla^{N-1}\Delta\phi\|_{L^{2}}^2
+\|\nabla^{N}(n_{\pm},\mathbb{E}_{\pm})\|
_{L^{2}}^2)\nonumber\\
&\quad\leq (N+s+\epsilon_0-1)(1+t)^{N+s+\epsilon_0-2}\|\nabla^{N-1}(n_{\pm},u_{\pm},\mathbb{E}_{\pm},\nabla\phi)\|_{H^{1}}^{2}\nonumber\\
&\quad\leq C(1+t)^{N+s+\epsilon_0-2}\cdot(1+t)^{-(N+s-1)}\leq C(1+t)^{\epsilon_0-1}.
\end{align}
Integrating \eqref{5.11} in time yields
\begin{align}\label{5.12}
&(1+t)^{N+s+\epsilon_0-1}\|\nabla^{N-1}(n_{\pm},u_{\pm},\mathbb{E}_{\pm},\nabla\phi)(t)\|_{H^{1}}^{2}\nonumber\\
&\quad+\int_{0}^{t}(1+\tau)^{N+s+\epsilon_0-1}(\|\nabla^{N}u_{\pm}\|_{H^{1}}^2
+\|\nabla^{N-1}\Delta\phi\|_{L^{2}}^2+\|\nabla^{N}(n_{\pm},\mathbb{E}_{\pm})\|
_{L^{2}}^2)\,d\tau\nonumber\\
&\quad\leq  C\|\nabla^{N-1}(n_{\pm},u_{\pm},\mathbb{E}_{\pm},\nabla\phi)(0)\|_{H^{1}}^{2}+\int_{0}^{t}C(1+\tau)^{\epsilon_0-1}\,d\tau
\leq C_0(1+t)^{\epsilon_0}.
\end{align}
Hence, \eqref{5.12} implies \eqref{5.9'}.
\end{proof}

\begin{Lemma}\label{le5.2}
Assume that the hypotheses of Theorem \ref{th1.1} hold.
Then, for any fixed $s\geq1$ and $0<\epsilon_{0}<1$, we have
\begin{align}\label{5.14}
  (1+t)^{N+s}\|\nabla^{N}(n_{\pm},u_{\pm},\mathbb{E}_{\pm},\nabla\phi)\|_{L^2}^2+(1+t)^{-\epsilon_{0}}\int_{0}^{t}(1+\tau)^{N+s+\epsilon_{0}}\|\nabla^{N+1} u_{\pm}\|_{L^2}^2 \,d\tau\leq C_0,
\end{align}
where $C_0$ is a constant independent of $t$.
\end{Lemma}
\begin{proof}
We apply $\nabla^{N}$ to Eqs. $\eqref{2.1}_{1}$--$\eqref{2.1}_{6}$, take the $L^2$ inner product of each resulting equation with $\nabla^{N}n_{-}$, $\nabla^{N}u^i_{-}$, $\nabla^{N}\mathbb{E}_{-}$, $\nabla^{N}n_{+}$, $\nabla^{N}u^i_{+}$, $\nabla^{N}\mathbb{E}_{+}$, respectively, and sum them up. This yields
\begin{align}\label{3.26}
 \frac{1}{2}&\frac{d}{dt}\int_{\mathbb{R}^3}|\nabla^{N}n_{\pm}|^2+|\nabla^{N}u_{\pm}|^2+|\nabla^{N}\mathbb{E}_{\pm}|^2\,dx\nonumber\\
 & +\int_{\mathbb{R}^3}\mu|\nabla^{N+1} u_{\pm}|^2+(\mu+\lambda)|\nabla^{N}\diver u_{\pm}|^2-\nabla^{N}\nabla_{i}\phi\cdot\nabla^{N}(u^i_{-}-u^i_{+})\,dx\nonumber\\
 &=\int_{\mathbb{R}^3}\nabla^{\ell}(-n_{\pm}\diver u_{\pm}-u_{\pm}\cdot\nabla n_{\pm})\cdot \nabla^{N}n_{\pm}\,dx+\int_{\mathbb{R}^3}\nabla^{N}(\nabla u_{\pm}\mathbb{E}_{\pm}-u_{\pm}\cdot\nabla \mathbb{E}_{\pm}): \nabla^{N}\mathbb{E}_{\pm}\,dx\nonumber\\
 &\quad+\int_{\mathbb{R}^3}\nabla^{N}\left[\mathbb{E}^{jk}_{\pm}\nabla_j\mathbb{E}^{ik}_{\pm}-u_{\pm}\cdot\nabla u^i_{\pm}+f_{\pm}(n_{\pm})\nabla_{i}n_{\pm}-\tfrac{n_{\pm}}{1+n_{\pm}}(\mu_{\pm}\Delta u^i_{\pm}+(\mu_{\pm}+\lambda_{\pm})\nabla_i\diver u_{\pm})\right]\cdot \nabla^{N}u^i_{\pm}\,dx\nonumber\\
 &:=P_{1}+P_{2}+P_{3}.
\end{align}
First, we estimate the term $P_{11}.$ Applying H\"{o}lder's, Sobolev's, and Young's inequalities, the product estimates in Lemma \ref{leA.7}, and \eqref{5.8'}, we obtain
\begin{align*}
P_{11}&=\int_{\mathbb{R}^3}\nabla^{N}(-n_{\pm}\diver u_{\pm})\cdot \nabla^{N}n_{\pm}\,dx\lesssim\|\nabla^{N}(n_{\pm}\diver u_{\pm})\|_{L^2}\|\nabla^{N}n_{\pm}\|_{L^2}\nonumber\\
 &\lesssim(\|\nabla^{N}n_{\pm}\|_{L^2}\|\nabla u_{\pm}\|_{L^\infty}+\|n_{\pm}\|_{L^\infty}\|\nabla^{N+1}u_{\pm}\|_{L^2})\|\nabla^{N}n_{\pm}\|_{L^2}\nonumber\\
 &\leq C\|\nabla^2 u_{\pm}\|_{H^1}\|\nabla^{N}n_{\pm}\|_{L^2}^2+C_{\epsilon}\|\nabla n_{\pm}\|_{H^1}^2\|\nabla^{N}n_{\pm}\|_{L^2}^2+\epsilon\|\nabla^{N+1}u_{\pm}\|_{L^2}^2\nonumber\\
 &\leq C(1+t)^{-(\frac{1+s}{2})}\|\nabla^{N}n_{\pm}\|_{L^2}^2+\epsilon\|\nabla^{N+1}u_{\pm}\|_{L^2}^2
\end{align*}
for small $\epsilon>0$.
 Similarly, we have
 \begin{align*}
P_{21}=\int_{\mathbb{R}^3}\nabla^{N}(\nabla u_{\pm}\mathbb{E}_{\pm})\cdot \nabla^{N}\mathbb{E}_{\pm}\,dx\leq C(1+t)^{-(1+\frac{s}{2})}\|\nabla^{N}\mathbb{E}_{\pm}\|_{L^2}^2+\epsilon\|\nabla^{N+1}u_{\pm}\|_{L^2}^2
\end{align*}
for small $\epsilon>0$.
Then, Lemma \ref{leA.7} and Sobolev's inequality give
\begin{align*}
P_{12}&=-\int_{\mathbb{R}^3}\nabla^{N}(u_{\pm}\cdot\nabla n_{\pm})\cdot\nabla^{N}n_{\pm}\,dx\nonumber\\
 & =-\int_{\mathbb{R}^3}(u_{\pm}\cdot\nabla\nabla^{N}n_{\pm}+[\nabla^{N},u_{\pm}]\cdot\nabla n_{\pm})\cdot\nabla^{N}n_{\pm}\,dx\nonumber\\
 &=-\int_{\mathbb{R}^3}u_{\pm}\cdot\nabla\frac{|\nabla^{N}n_{\pm}|^2}{2}\,dx-\int_{\mathbb{R}^3}[\nabla^{N},u_{\pm}]\cdot\nabla n_{\pm}\cdot\nabla^{N}n_{\pm}\,dx\nonumber\\
 &=\frac{1}{2}
 \int_{\mathbb{R}^3}\diver u_{\pm}|\nabla^{N}n_{\pm}|^2\,dx-\int_{\mathbb{R}^3}[\nabla^{N},u_{\pm}]\cdot\nabla n_{\pm}\cdot\nabla^{N}n_{\pm}\,dx\nonumber\\
 &\lesssim\|\nabla u_{\pm}\|_{L^\infty}\|\nabla^{N}n_{\pm}\|_{L^2}^2+(\|\nabla u_{\pm}\|_{L^{\infty}}\|\nabla^{N-1}\nabla n_{\pm}\|_{L^2}+\|\nabla^N u_{\pm}\|_{L^2}\|\nabla n_{\pm}\|_{L^\infty})\|\nabla^N n_{\pm}\|_{L^2}\nonumber\\
 &\leq C(1+t)^{-(1+\frac{s}{2})}\|\nabla^{N}(n_{\pm},u_{\pm})\|_{L^2}^2+\epsilon\|\nabla^{N+1}u\|_{L^2}^2
\end{align*}
for small $\epsilon>0$.
We thus obtain
\begin{align}\label{n3.22}
P_{1}=P_{11}+P_{12}\leq C(1+t)^{-(1+\frac{s}{2})}\|\nabla^{N}(n_{\pm},u_{\pm})\|_{L^2}^2+\epsilon\|\nabla^{N+1}u_{\pm}\|_{L^2}^2
\end{align}
for small $\epsilon>0$.
By the same argument used for $P_{12}$, we have
 \begin{align*}
P_{22}=\int_{\mathbb{R}^3}\nabla^{N}(u_{\pm}\cdot\nabla \mathbb{E}_{\pm})\cdot \nabla^{N}\mathbb{E}_{\pm}\,dx\leq C(1+t)^{-(1+\frac{s}{2})}\|\nabla^{N}(n_{\pm},\mathbb{E}_{\pm})\|_{L^2}^2+\epsilon\|\nabla^{N+1}u\|_{L^2}^2
\end{align*}
for small $\epsilon>0$.
Hence,
\begin{align}\label{n3.23}
P_{2}=P_{21}+P_{22}\leq C(1+t)^{-(1+\frac{s}{2})}\|\nabla^{N}(n_{\pm},\mathbb{E}_{\pm})\|_{L^2}^2+\epsilon\|\nabla^{N+1}u_{\pm}\|_{L^2}^2
\end{align}
for small $\epsilon>0$.
From $f_{\pm}(n_{\pm})\sim n_{\pm}$ and Lemma \ref{leA.6}, we get
\begin{align*}
 P_{31}&=\int_{\mathbb{R}^3}\nabla^{N}(\mathbb{E}^{jk}_{\pm}\nabla_{j}\mathbb{E}^{ik}_{\pm}-u_{\pm}\cdot\nabla u^{i}_{\pm}+f_{\pm}(n_{\pm})
 \nabla_{i}n_{\pm})\cdot\nabla^{N}u^i_{\pm}\,dx\nonumber\\
 &=-\int_{\mathbb{R}^3}\nabla^{N-1}(\mathbb{E}^{jk}_{\pm}\nabla_{j}\mathbb{E}^{ik}_{\pm}-u_{\pm}\cdot\nabla u^{i}_{\pm}+f_{\pm}(n_{\pm})
 \nabla_{i}n_{\pm})\cdot\nabla^{N+1}u^i_{\pm}\,dx\nonumber\\
 &\lesssim\|\nabla^{N-1}(\mathbb{E}^{jk}_{\pm}\nabla_{j}\mathbb{E}^{ik}_{\pm}-u_{\pm}\cdot\nabla u^{i}_{\pm}+f_{\pm}(n_{\pm})
 \nabla_{i}n_{\pm})\|_{L^2}\|\nabla^{N+1}u_{\pm}\|_{L^2}\nonumber\\
 &\lesssim(\|\nabla^{N-1}\mathbb{E}_{\pm}\|_{L^2}\|\nabla \mathbb{E}_{\pm}\|_{L^\infty}+\|\mathbb{E}_{\pm}\|_{L^\infty}\|\nabla^{N} \mathbb{E}_{\pm}\|_{L^2})\|\nabla^{N+1}u_{\pm}\|_{L^2}\nonumber\\
 &\quad+(\|\nabla^{N-1}u_{\pm}\|_{L^2}\|\nabla u_{\pm}\|_{L^\infty}+\|u_{\pm}\|_{L^\infty}\|\nabla^{N} u_{\pm}\|_{L^2})\|\nabla^{N+1}u_{\pm}\|_{L^2}\nonumber\\
 &\quad+(\|\nabla^{N-1}f_{\pm}(n_{\pm})\|_{L^2}\|\nabla n_{\pm}\|_{L^\infty}+\|f_{\pm}(n_{\pm})\|_{L^\infty}\|\nabla^{N} n_{\pm}\|_{L^2})\|\nabla^{N+1}u_{\pm}\|_{L^2}\nonumber\\
 &\leq C(1+t)^{-(1+s)}\|\nabla^{N}(n_{\pm},u_{\pm},\mathbb{E}_{\pm})\|_{L^2}^2+C(1+t)^{-(1+2s+N)}+\epsilon\|\nabla^{N+1}u_{\pm}\|_{L^2}^2
\end{align*}
for small $\epsilon>0$.
For the term $P_{32},$ we have
\begin{align*}
 P_{32}&=-\int_{\mathbb{R}^3}\nabla^{N}[\tfrac{n_{\pm}}{1+n_{\pm}}(\mu_{\pm}\Delta u^i_{\pm}+(\mu_{\pm}+\lambda_{\pm})\nabla_i\diver u_{\pm})]\cdot \nabla^{N}u^i_{\pm}\,dx\nonumber\\
 &=-\int_{\mathbb{R}^3}\nabla^{N}[\mu_{\pm}\diver(\tfrac{n_{\pm}}{1+n_{\pm}}\nabla u^i_{\pm})]\cdot\nabla^{N}u^i_{\pm}\,dx
 +\int_{\mathbb{R}^3}\nabla^{N}[\mu_{\pm}\nabla(\tfrac{n_{\pm}}{1+n_{\pm}})\nabla u^i_{\pm}]\cdot\nabla^{N}u^i_{\pm}\,dx\nonumber\\
 &\quad-\int_{\mathbb{R}^3}\nabla^{N}[(\mu_{\pm}+\lambda_{\pm})\nabla_{i}(\tfrac{n_{\pm}}{1+n_{\pm}}\diver u_{\pm})]\cdot\nabla^{N}u^i_{\pm}\,dx
 +\int_{\mathbb{R}^3}\nabla^{N}[(\mu_{\pm}+\lambda_{\pm})\nabla_{i}(\tfrac{n_{\pm}}{1+n_{\pm}})\diver u_{\pm}]\cdot\nabla^{N}u^i_{\pm}\,dx\nonumber\\
 &=\int_{\mathbb{R}^3}\nabla^{N}[\mu(\tfrac{n_{\pm}}{1+n_{\pm}}\nabla u^i_{\pm})]\cdot\nabla^{N+1}u^i_{\pm}\,dx
 -\int_{\mathbb{R}^3}\nabla^{N-1}[\mu\nabla(\tfrac{n_{\pm}}{1+n_{\pm}})\nabla u^i_{\pm}]\cdot\Delta\nabla^{N-1}u^i_{\pm}\,dx\nonumber\\
 &\quad+\int_{\mathbb{R}^3}\nabla^{N}[(\mu_{\pm}+\lambda_{\pm})(\tfrac{n_{\pm}}{1+n_{\pm}}\diver u_{\pm})]\cdot\nabla^{N}\nabla_{i}u^i_{\pm}\,dx
 -\int_{\mathbb{R}^3}\nabla^{N-1}[(\mu_{\pm}+\lambda_{\pm})\nabla_{i}(\tfrac{n_{\pm}}{1+n_{\pm}})\diver u_{\pm}]\cdot\Delta\nabla^{N-1}u^i_{\pm}\,dx\nonumber\\
 &\lesssim\|\nabla^{N}(\tfrac{n_{\pm}}{1+n_{\pm}}\nabla u^i_{\pm})\|_{L^2}\|\nabla^{N+1}u_{\pm}\|_{L^2}+\|\nabla^{N-1}[\nabla(\tfrac{n_{\pm}}{1+n_{\pm}})\nabla u^i_{\pm}]\|_{L^{2}}\|\nabla^{N+1}u_{\pm}\|_{L^2}\nonumber\\
 &\quad +\|\nabla^{N}(\tfrac{n_{\pm}}{1+n_{\pm}}\diver u_{\pm})\|_{L^2}\|\nabla^{N+1}u_{\pm}\|_{L^2}+\|\nabla^{N-1}[\nabla_{i}(\tfrac{n_{\pm}}{1+n_{\pm}})\diver u_{\pm}]\|_{L^{2}}\|\nabla^{N+1}u_{\pm}\|_{L^2}\nonumber\\
 &\lesssim(\|n_{\pm}\|_{L^\infty}\|\nabla^{N+1}u_{\pm}\|_{L^2}+\|\nabla^{N}n_{\pm}\|_{L^2}\|\nabla u_{\pm}\|_{L^\infty})\|\nabla^{N+1}u_{\pm}\|_{L^2}\nonumber\\
 &\quad+(\|\nabla^{N}n_{\pm}\|_{L^2}\|\nabla u_{\pm}\|_{L^\infty}+\|\nabla n_{\pm}\|_{L^\infty}\|\nabla^{N} u_{\pm}\|_{L^2})\|\nabla^{N+1}u_{\pm}\|_{L^2}\nonumber\\
 &\leq (C\delta_0+\epsilon)\|\nabla^{N+1}u_{\pm}\|_{L^2}^2+C(1+t)^{-(1+s)}\|\nabla^{N} (n_{\pm},u_{\pm})\|_{L^2}^2
\end{align*}
for small $\epsilon,\delta_0>0$.
Consequently,
\begin{align}\label{n3.24}
P_{3}=P_{31}+P_{32}\leq C(1+t)^{-(1+s)}\|\nabla^{N}(n_{\pm},u_{\pm},\mathbb{E}_{\pm})\|_{L^2}^2+C(1+t)^{-(1+2s+N)}+(C\delta_0+\epsilon)\|\nabla^{N+1}u_{\pm}\|_{L^2}^2
\end{align}
for small $\epsilon,\delta_0>0$.
Moreover, by H\"{o}lder's inequality, Sobolev's inequality, Young's inequality, product estimates in Lemma \ref{leA.7} and \eqref{5.8'}, we obtain from \eqref{3.20} that
\begin{align}\label{n3.20}
&-\int_{\mathbb{R}^3}\nabla^{N}(\nabla_{i}\phi)\cdot \nabla^{N}(u^{i}_{-}-u^{i}_{+})\,dx\nonumber\\&=\frac{1}{2}\frac{d}{dt}\int_{\mathbb{R}^3}|\nabla^{N}\nabla\phi|^{2}\,dx
 +\int_{\mathbb{R}^3}\nabla^{N}(n_{-}u_{-})\cdot\nabla^{N}\nabla\phi-\nabla^{N}(n_{+}u_{+})\cdot \nabla^{N}\nabla\phi \,dx\nonumber\\
&\gtrsim\frac{1}{2}\frac{d}{dt}\int_{\mathbb{R}^3}|\nabla^{N}\nabla\phi|^{2}\,dx-\|\nabla^{N+1}\phi\|_{L^2}(\|\nabla^{N}  n_{\pm}\|_{L^2}\|u_{\pm}\|_{L^{\infty}}
+\|\nabla^{N} u_{\pm}\|_{L^2}\|n_{\pm}\|_{L^{\infty}})\nonumber\\
&\gtrsim\frac{1}{2}\frac{d}{dt}\int_{\mathbb{R}^3}|\nabla^{N}\nabla\phi|^{2}\,dx-C(\|\nabla^{N+1} \phi\|_{L^2}^2+\|\nabla^{N} n_{\pm}\|_{L^2}^2)\|u_{\pm}\|_{L^{\infty}}\nonumber\\
&\quad-C(\|\nabla^{N+1}\phi\|_{L^2}^2+\|\nabla^{N} u_{\pm}\|_{L^2}^2)\|n_{\pm}\|_{L^{\infty}}\nonumber\\
&\gtrsim\frac{1}{2}\frac{d}{dt}\int_{\mathbb{R}^3}|\nabla^{N}\nabla\phi|^{2}\,dx-C(\|\nabla^{N+1} \phi\|_{L^2}^2+\|\nabla^{N} n_{\pm}\|_{L^2}^2)\|\nabla u_{\pm}\|_{H^{1}}\nonumber\\
&\quad-C(\|\nabla^{N+1}\phi\|_{L^2}^2+\|\nabla^{N} u_{\pm}\|_{L^2}^2)\|\nabla n_{\pm}\|_{H^{1}}\nonumber\\
&\gtrsim\frac{1}{2}\frac{d}{dt}\int_{\mathbb{R}^3}|\nabla^{N}\nabla\phi|^{2}\,dx-C(1+t)^{-\frac{1+s}{2}}\|\nabla^{N}(n_{\pm},u_{\pm},\nabla\phi)\|_{L^2}^2.
\end{align}
Combining the preceding estimates \eqref{3.26}--\eqref{n3.20} and using the assumption $s\geq 1$, we obtain
\begin{align}\label{5.20}
&\frac{d}{dt}\|\nabla^{N}(n_{\pm},u_{\pm},\mathbb{E}_{\pm},\nabla\phi)\|_{L^2}^2+\|\nabla^{N+1} u_{\pm}\|_{L^2}^2\nonumber\\
 &\leq C(1+t)^{-\frac{1+s}{2}}\|\nabla^{N}(n_{\pm},u_{\pm},\mathbb{E}_{\pm},\nabla\phi)\|_{L^2}^2+C(1+t)^{-(1+2s+N)}\nonumber\\
 &\leq C(1+t)^{-1}\|\nabla^{N}(n_{\pm},u_{\pm},\mathbb{E}_{\pm},\nabla\phi)\|_{L^2}^2+C(1+t)^{-(1+s+N)}.
\end{align}
As a result, multiplying the above inequality \eqref{5.20} by $(1+t)^{N+s+\epsilon_0}$ and integrating in time, and using \eqref{5.9'} from Lemma \ref{le5.1}, yields
\begin{align*}
&(1+t)^{N+s+\epsilon_0}\|\nabla^{N}(n_{\pm},u_{\pm},\mathbb{E}_{\pm},\nabla\phi)\|_{L^2}^2+\int_{0}^{t}(1+\tau)^{N+s+\epsilon_0}\|\nabla^{N+1} u_{\pm}\|_{L^2}^2\,d\tau\nonumber\\
 &\leq \|\nabla^{N}(n_{0\pm},u_{0\pm},\mathbb{E}_{0\pm},\nabla\phi_0)\|_{L^2}^2+C\int_{0}^{t}(1+\tau)^{N+s+\epsilon_0-1}\|\nabla^{N}(n_{\pm},u_{\pm},\mathbb{E}_{\pm},\nabla\phi)\|_{L^2}^2\,d\tau+C\int_{0}^{t}(1+\tau)^{\epsilon_0-1}\,d\tau\nonumber\\
 &\leq C(1+\|\nabla^{N}(n_{0\pm},u_{0\pm},\mathbb{E}_{0\pm},\nabla\phi_0)\|_{L^2}^2)+C(1+t)^{\epsilon_0}\nonumber\\
 &\leq C_0(1+t)^{\epsilon_0}.
\end{align*}
Thus we complete the proof of Lemma \ref{le5.2}.
\end{proof}

Moreover, it follows directly from \eqref{5.14} in Lemma \ref{le5.2} that
\begin{align*}
  \|\nabla^{N}(n_{\pm},u_{\pm},\mathbb{E}_{\pm},\nabla\phi)\|_{L^2}^2\leq C(1+t)^{-(N+s)}.
\end{align*}
Thus we obtain the decay rates \eqref{1.5} for $\ell=N$, which, together with $\Delta\phi=\rho_{-}-\rho_{+}$, yields the decay rates \eqref{1.6}:
\begin{align*}
\|\nabla^{N-1}(\rho_{-}-\rho_{+})\|_{L^2}=\|\nabla^{N}\Delta\phi\|_{L^2}
\lesssim\|\nabla^{N}\nabla\phi\|_{L^2}
\leq C_0(1+t)^{-\frac{N+s}{2}}.
\end{align*}

\textbf{Step 4.} Uniform-in-time bounds for negative Sobolev and Besov norms.

Finally, it remains to prove the estimates \eqref{1.3} and \eqref{1.4} in Theorem \ref{th1.1}. For $s\in (0,\frac{1}{2}],$ integrating \eqref{4.1} in time yields
\begin{align*}
&\|(n_{\pm},u_{\pm},\mathbb{E}_{\pm},\nabla\phi)(t)\|_{\dot{H}^{-s}}^2\nonumber\\
&\lesssim\|(n_{0\pm},u_{0\pm},\mathbb{E}_{0\pm},\nabla\phi_0)\|_{\dot{H}^{-s}}^2+\int_{0}^{t}(\|n_{\pm}\|_{H^{2}}^{2}+\|\nabla \mathbb{E}_{\pm}\|_{H^{1}}^{2}+\|\nabla u_{\pm}\|_{H^{2}}^{2})
  \|(n_{\pm},u_{\pm},\mathbb{E}_{\pm},\nabla\phi)(\tau)\|_{\dot{H}^{-s}}\,d\tau\nonumber\\&\leq C_0+C_0\sup_{0\leq\tau\leq t}\|(n_{\pm},u_{\pm},\mathbb{E}_{\pm},\nabla\phi)(t)\|_{\dot{H}^{-s}}.
\end{align*}
It follows immediately that \eqref{1.3} holds for $s\in (0,\frac{1}{2}]$. Then we consider the case $s\in(\frac12,\frac32).$ For $s=\frac{1}{2},$ we have
\begin{align}\label{5.8}
D_{\ell}^{N}(t)\leq C_0(1+t)^{-(\ell+\frac12)}, \quad \ell=0,1,\dots,N-1,
\end{align}
and
\begin{align}\label{5.9}
\|\nabla^{\ell}(\rho_{-}-\rho_{+})\|_{L^2}^2\leq C_0(1+t)^{-(\ell+\frac32)}, \quad \ell=0,1,\dots,N-2.
\end{align}
Using the fact that $\dot{H}^{-s}\cap L^{2}\subset\dot{H}^{-s'}$ for any $s'\in[0,s]$, together with \eqref{4.2} and \eqref{5.8}--\eqref{5.9}, we obtain
\begin{align*}
&\|(n_{\pm},u_{\pm},\mathbb{E}_{\pm},\nabla\phi)(t)\|_{\dot{H}^{-s}}^2\nonumber\\
&\quad\lesssim\|(n_{0\pm},u_{0\pm},\mathbb{E}_{0\pm},\nabla\phi_0)\|_{\dot{H}^{-s}}^2\nonumber\\
&\quad+\int_{0}^{t}(\|n_{\pm}\|_{H^{2}}+\|\nabla(u_{\pm},\mathbb{E}_{\pm})\|_{H^{1}})^{\frac{5}{2}-s}(\|(n_{\pm},\mathbb{E}_{\pm})\|_{L^{2}}+\|u_{\pm}\|_{H^{1}})^{s-\frac{1}{2}}
\|(n_{\pm},u_{\pm},\mathbb{E}_{\pm},\nabla\phi)(\tau)\|_{\dot{H}^{-s}}\,d\tau\nonumber\\
&\quad\leq C_0+C_0\int_{0}^{t}(1+\tau)^{-\frac{3}{4}(\frac{5}{2}-s)}\cdot(1+\tau)^{-\frac{1}{4}(s-\frac{1}{2})}\,d\tau
\cdot\sup_{0\leq\tau\leq t}\|(n_{\pm},u_{\pm},\mathbb{E}_{\pm},\nabla\phi)(\tau)\|_{\dot{H}^{-s}}\nonumber\\
&\quad\leq C_0+C_0\sup_{0\leq\tau\leq t}\|(n_{\pm},u_{\pm},\mathbb{E}_{\pm},\nabla\phi)(\tau)\|_{\dot{H}^{-s}}.
\end{align*}
Hence \eqref{1.3} follows. A similar argument proves \eqref{1.4}. This completes the proof of Theorem \ref{th1.1}.

\section*{Acknowledgment}

This work was partially supported by National Key R\&D Program of China (No. 2021YFA1002900).
Yong Wang was partially supported by Guangdong Provincial Key Laboratory of Applied Mathematics and Artificial Intelligence (No. 2026B1212020015).
Wenpei Wu was partially supported by the Hunan Provincial Natural Science Foundation of China (No. 2025JJ60069) and the NSF of China (No. 12401298).

\bigskip
	
{\bf Data Availability:} No data were used for the research described in the article.

\bigskip
	
{\bf Conflict of Interest:} The authors declare that they have no conflict of interest.


\def\cprime{$'$}

\end{document}